\documentclass[5p,authoryear]{elsarticle}
\usepackage{natbib}
\usepackage{graphicx}

\usepackage{amsmath,amssymb,mathrsfs}
\usepackage{algorithm}
\usepackage[commentColor=blue]{algpseudocodex}
    \algnewcommand\algorithmicinput{\textbf{Input:}}
    \algnewcommand\Input{\item[\algorithmicinput]}
\usepackage{lmodern}
\usepackage{microtype}
\usepackage{dsfont}
\usepackage{amsmath,amssymb,amsfonts}
\usepackage{anyfontsize}
\usepackage{cite}
\usepackage{enumitem}
\usepackage{dsfont}
\usepackage{lmodern}
\usepackage{mathtools}
    \mathtoolsset{showonlyrefs}
\usepackage{mathrsfs}
\usepackage{theorem}

\newcommand{\ind}[1]{\mathds{1}_{#1}}

\newcommand{\E}{\mathbb{E}}
\newcommand{\R}{\mathbb{R}}
\newcommand{\N}{\mathbb{N}}
\newcommand{\Prob}{\mathbb{P}}

\newcommand{\bd}{\mathbf{d}}
\newcommand{\be}{\mathbf{e}}

\newcommand{\bg}{\mathbf{g}}
\newcommand{\mbm}{\mathbf{m}}

\newcommand{\bv}{\mathbf{v}}
\newcommand{\bw}{\mathbf{w}}
\newcommand{\by}{\mathbf{y}}

\newcommand{\bK}{\mathbf{K}}
\newcommand{\bP}{\mathbf{P}}
\newcommand{\bR}{\mathbf{R}}

\newcommand{\cC}{\mathcal{C}}

\newcommand{\cF}{\mathcal{F}}

\newcommand{\cG}{\mathcal{G}}
\newcommand{\cJ}{\mathcal{J}}

\newcommand{\cL}{\mathcal{L}}

\newcommand{\cO}{\mathcal{O}}
\newcommand{\cR}{\mathcal{R}}

\newcommand{\cT}{\mathcal{T}}
\newcommand{\cX}{\mathcal{X}}

\newcommand{\sA}{\mathscr{A}}
\newcommand{\sB}{\mathscr{B}}
\newcommand{\sC}{\mathscr{C}}
\newcommand{\sD}{\mathscr{D}}
\newcommand{\sF}{\mathscr{F}}
\newcommand{\sI}{\mathscr{I}}

\newcommand{\sX}{\mathscr{X}}
\newcommand{\sY}{\mathscr{Y}}

\newcommand{\fK}{\mathfrak{K}}
\newcommand{\ft}{\mathfrak{t}}

\DeclareMathOperator{\st}{s.t.}
\DeclareMathOperator{\arsinh}{arsinh}
\DeclareMathOperator{\Proj}{Proj}
\DeclareMathOperator{\Unif}{Unif}
\DeclareMathOperator{\Geom}{Geom}
\DeclareMathOperator{\diag}{diag}
\DeclareMathOperator{\sign}{sign}

\newcommand{\Eval}{\mathsf{Eval}}

\newtheorem{theorem}{Theorem}
\newtheorem{lemma}[theorem]{Lemma}
\newtheorem{corollary}[theorem]{Corollary}
\newtheorem{assumption}{Assumption}
\newtheorem{remark}{Remark}
\newtheorem{definition}{Definition}

\newcommand{\mfeqtag}[1]{%
  \refstepcounter{equation}\label{#1}\hfill\textup{(\theequation)}}

\allowdisplaybreaks[1]
\begin{document}

\begin{frontmatter}
\title{Exact Mirror Geometry of ReLU Policy Gradient for \\Homogeneously Constrained LQR: The Scalar Case}

\author[Rice]{Jhojan A. Rodriguez-Gil}\ead{jr200@rice.edu}
\author[Rice]{Cesar A. Uribe}\ead{ceauribe@rice.edu}

\address[Rice]{
Department of Electrical and Computer Engineering, Rice University \\
Houston, TX 77005, USA
}

\begin{abstract}
We study the exact mirror geometry of policy-gradient dynamics for the homogeneously constrained linear-quadratic regulator (LQR) in the scalar case.
It is known that the optimal controller for the constrained LQR in this setting is piecewise linear, and thus can be represented exactly by a ReLU network.
However, representability does not imply that policy gradient will learn the optimal controller. 
Therefore, we focus on analyzing the geometry of the training dynamics and the global convergence of policy gradient in ReLU-parameterized controllers.
We establish that the constrained gain problem has a unique finite-cost KKT point whose controller is optimal among all admissible controllers.
We prove that the projected weight flow induces an exact projected mirror flow on the residual gains, with an initialization-dependent hypentropy potential and a feasible set that is a product of half-lines in mirror coordinates.
Under the stated initialization conditions, the projected weight flow is globally well-posed and preserves feasibility and activation groups.
The cost gap decays exponentially, and the gains and weights converge exponentially to the optimal gain pair and an initialization-dependent global minimizer, respectively.
Additionally, we propose a rollout-based discrete-time algorithm with exact policy evaluation from noiseless transitions and a Bellman acceptance test. Every applied action is feasible, and the retained controllers have nonincreasing finite cost and converge almost surely to the optimal controller under the stated initialization and sampling conditions for discounted costs.
Numerical experiments illustrate these results.
\end{abstract}

\begin{keyword} 
optimization-based controller synthesis; constrained LQR; policy optimization; ReLU parameterization. 
\end{keyword} 

\end{frontmatter}

\section{Introduction}

The seminal work of \citet{fazel2018global} and subsequent studies~\citep{malik2019derivative,bhandari2024global,moghaddam2025sample} have connected the linear-quadratic regulator (LQR) problem with learning: instead of designing a control law, they learn it with policy gradient methods. Specifically, given a parametrized controller class, policy gradient minimizes the cost via iterative algorithms. 

For unconstrained LQR, policies can be parameterized directly by their gain, where gradient dominance supports global convergence under suitable initialization and step-size conditions~\citep{fazel2018global,hu2023toward}, with available analysis for natural-gradient and Gauss--Newton methods~\citep{fazel2018global}, as well as sample-complexity bounds for model-free approaches~\citep{malik2019derivative,moghaddam2025sample}.

Beyond direct gains, policy-gradient has been studied in overparameterized actor--critic settings~\citep{wang2020neuralpg}, parameterizations that enforce closed-loop stability by construction~\citep{furieri2022neural}, learning nonlinear dynamical models~\citep{revay2024recurrent}, and a general framework that analyzes how parameterizations affect the optimization landscape~\citep{levin2025effect}. Moreover, for continuous-time LQR, gradient-flow analyses of linear neural parametrization have established stability and convergence~\citep{oliveira2025convergence}, including almost-global exponential convergence~\citep{wafi2026almost}. 

Nonetheless, constraints appear naturally in control problems as actuator limits and safety requirements that must hold for every closed-loop trajectory, as in model predictive control (MPC)~\citep{mayne2000constrained}, or for continuous-time optimization, where \textit{anytime solvers} maintain feasibility throughout their evolution~\citep{allibhoy2025anytime}.
Constrained RL~\citep{altman1999constrained,achiam2017constrained,paternain2019constrained,gu2024review} and risk-constrained LQR~\citep{zhao2023global} formulations constrain expected cumulative costs without ensuring feasibility along individual trajectories, and primal--dual methods typically guarantee feasibility only asymptotically or on average over iterates. On the other hand, safe stochastic policy parameterizations can enforce hard constraints during learning and exploration~\citep{suttle2024sampling,sharma2026safe}.
For LQR, \citet{sharma2026safepglqr} show that their truncated stochastic policy adds a gain-dependent term to the cost.
Here, we retain the standard LQR objective under deterministic feedback.

Our main observation is that explicit linear-quadratic MPC with polyhedral constraints has optimal continuous piecewise-affine control laws~\citep{bemporad2002explicit}, which deep ReLU networks can represent exactly~\citep{karg2020efficient}.
Consequently, ReLU parametrizations are a reasonable alternative for constrained LQR due to their natural fit on constrained control problems and the approximation properties of ReLU networks~\citep {yarotsky2017error}.

However, even with exact representability, training the network differs from directly optimizing its gains.
The nonlinear, redundant map from weights to gains induces an initialization-dependent geometry.
The gains determine the closed-loop trajectories, which can switch between regions and change the cost that drives learning.
We therefore ask the following natural question: \emph{How does training the ReLU weights affect the gains, and can it preserve hard constraints while converging to an optimal controller?}

These questions are inherently connected to the training dynamics of ReLU networks, which have been widely studied recently. In general, for shallow ReLU networks, the training loss is nonconvex, with spurious minima~\citep{safran2018spurious,safran2021effects}, and non-differentiable saddle points~\citep{wu2025loss}.
Nonetheless, exact results can be obtained in reduced settings, such as initialization-dependent learning regimes with univariate inputs~\citep{williams2019gradient} and saddle-to-saddle dynamics with orthogonal inputs~\citep{boursier2022gradient}, while function-space analyses cover both univariate~\citep{savarese2019how} and multivariate inputs~\citep{ongie2020function}.

Understanding training dynamics has led to foundational insights, including the supervised fitting of a linear target with a bias-free, one-hidden-layer, two-neuron network \citep{tinaz2026when}, the effect of bias removal on ReLU expressivity under square and logistic losses~\citep{zhang2025when}, and the analysis of discrete-time dynamics of a one-hidden-layer, bias-free ReLU controller for the unconstrained LQR \citep{rodriguezgil2026training}. Additional works include population gradient flow for a two-neuron teacher--student model in a minimal multi-index setting~\citep{li2026gradient} and hypentropy mirror flows for two-layer diagonal linear networks~\citep{woodworth2020kernel,papazov2024leveraging}.
However, to the best of our knowledge, the training dynamics and global convergence of policy gradient for homogeneously constrained scalar LQR with ReLU-parametrized controllers remain largely unexplored. 

In this paper, we study the training dynamics, feasibility during training, and the optimality of the policy gradient for scalar LQR with homogeneous linear state--input constraints, using residual, bias-free, one-hidden-layer ReLU controllers.
In one dimension, homogeneity makes the optimal feedback law linear on each half-line, and a bias-free ReLU controller can represent it exactly with the origin as its only breakpoint. This fixed partition lets us isolate how the network weights shape learning. Even when two different networks implement the same initial controller, their weight updates can drive the gain vector in different directions. The gains can also interact through the closed loop, since a trajectory that crosses the origin experiences both feedback laws. For vector states, a weight update can additionally rotate a neuron’s activation hyperplane, changing which feedback law applies at a given state. The scalar setting therefore allows us to characterize the learning dynamics exactly while retaining both closed-loop switching and the requirement that hard constraints hold throughout training.
Specifically, our contributions are:
\begin{enumerate}[label={(C\arabic*).},ref=C\arabic*, wide, itemsep=1pt, parsep=-1pt, topsep=-0pt, partopsep=-1pt]
    \item We prove that the constrained gain problem has a unique KKT point with finite cost, whose controller is optimal among all admissible controllers.
    We also establish quadratic growth and the dominance of the projected gradient over the entire feasible finite-cost domain.

    \item For suitable initializations, we prove that the projected weight flow is globally well-posed, preserves feasibility and activation groups, and induces an exact projected mirror flow on the residual gains with one initialization-dependent hypentropy parameter per gain.

    \item For every feasible finite-cost gain pair realized by suitable initial weights, we derive explicit exponential rates for the cost gap, gains, and weights.
    The gains converge to the unique optimal pair and the weights to an initialization-dependent global minimizer of the network problem.

    \item We construct a rollout-based projected mirror iteration that ensures feasibility of every applied action and uses a Bellman acceptance test to preserve finite cost.
    Using exact policy evaluation from noiseless transitions, we prove almost-sure convergence to the weight limit in~(C3) from the same initialization, for discounted costs and under the stated sampling conditions.
\end{enumerate}

\citet{wu2019explicit} characterize optimal feedback laws for constrained scalar-state stochastic LQ problems, and \citet{bhandari2024global} establish conditions under which stationary points of policy optimization are globally optimal.
Here, the gain-level KKT conditions imply Bellman optimality and identify a unique optimal gain pair.
For ReLU controllers, \citet{chen2018approximating} enforce feasibility through input projection, while \citet{rodriguezgil2026training} characterize the gain dynamics induced by unconstrained policy gradient.
We connect these directions by characterizing how weight-space projection shapes the gain dynamics.
Building on the correspondence between gradient and mirror flows studied by \citet{li2022implicit}, we establish global exponential convergence and derive an explicit, initialization-dependent hypentropy geometry that remains valid when constraints become active.
Finally, \citet{sharma2026safepglqr} develop a stochastic policy approach for model-free LQR with hard constraints.
We complement their approach with a feasible projected mirror iteration that converges almost surely to the same weight limit as the continuous projected flow.

The rest of the paper is organized as follows.
Section~\ref{section_problem_formulation} presents the problem, the controller, the training setup, and the main results.
We prove Theorem~\ref{thm_kkt_minimizer} in Section~\ref{section_controller_level_analysis}, Theorems~\ref{thm_gain_dynamics} and~\ref{thm_weight_realization} in Section~\ref{section_parameter_level_analysis}, and Theorem~\ref{thm_model_free} in Section~\ref{section_model_free}.
Sections~\ref{section_numerics}--\ref{section_conclusions} present numerical results and conclusions.

\emph{Notation.} For $z \in \R$, $[z]_{\pm} \triangleq \max\{\pm z,0\}$ so that $z = [z]_{+} {-} [z]_{-}$ and $z^2 = [z]_{+}^2 {+} [z]_-^2$.
Let $\be_i$ be the $i$-th standard basis vector.
$\Geom$ is supported on $\{0,1,\ldots\}$.

\section{Problem Formulation and Main Results}
\label{section_problem_formulation}

Consider the scalar discrete-time LTI system
\begin{equation}\label{eq_system}
    x_{t+1}=ax_t+bu_t,
\end{equation}
with state $x_t \in \R$, input $u_t \in \R$, parameters $a, b \in \R$, $b \ne 0$, and stage cost $\ell(x, u) = q x^2 + r u^2$, $q, r>0$.
For a deterministic controller $\mu$, control law $u_t = \mu(x_t)$, and distribution $\cX_0$, define $\cJ(\mu) \triangleq \E_{x_0 \sim \cX_0} [\sum_{t=0}^{\infty} \gamma^t \ell(x_t, \mu(x_t))]$, where \eqref{eq_system} reads $x_{t+1} = a x_t + b \mu(x_t)$ and $\gamma \in (0,1]$ is the discount factor ($\gamma=1$ gives the undiscounted cost).
Moreover, $\mu$ must satisfy $n_c \ge 1$ homogeneous linear state--input constraints $c_{x,\iota}x + c_{u,\iota}u \le 0$, $\iota = 1,\dots,n_c$, with $c_{u,\iota} > 0$ (without loss of generality, Remark~\ref{rem}) and $c_{x,\iota} \in \R$.
A stationary, measurable controller $\mu$ is admissible if $\cJ(\mu)<\infty$ and $c_{x,\iota}x_t+c_{u,\iota}\mu(x_t)\le0$ for all $t\ge0$, all $\iota$, and $\cX_0$-a.e.\ $x_0$; we seek an admissible controller of minimum cost.
Let $\sX_1\triangleq[0,\infty)$ and $\sX_2\triangleq(-\infty,0)$, for gains $\bK=(K_1,K_2)\in\R^2$, define
\begin{equation}\label{eq_piecewise_controller}
    \mu_{\bK}(x)\triangleq K_1x\ind{\{x\in\sX_1\}}+K_2x\ind{\{x\in\sX_2\}}.
\end{equation}
Write $\cJ(\bK)\triangleq\cJ(\mu_{\bK})\in[0,\infty]$ and let $\sD\triangleq\{\bK\in\R^2:\cJ(\bK)<\infty\}$ be the finite-cost gain set.
Hence, we solve
\begin{equation} \label{eq_gain_const_problem}
    \min_{\bK \in \sD} \; \cJ(\mu_{\bK}) 
    \quad
    \st
    \quad c_{x,\iota} x_t + c_{u,\iota} \mu_{\bK}(x_t) \le 0,
\end{equation}
for all $t \ge 0$, for $\iota = 1, \dots, n_c$ and for $\cX_0$-a.e. $x_0$.
Define $\kappa_{\iota} \triangleq -c_{x, \iota} / c_{u, \iota}$, and set $\bar{\kappa}_1 \triangleq \min_{\iota} \kappa_{\iota}$ and $\bar{\kappa}_2 \triangleq \max_{\iota} \kappa_{\iota}$.
Let $\sC_1 \triangleq (-\infty, \bar{\kappa}_1]$,  $\sC_2 \triangleq [\bar{\kappa}_2,\infty)$, and $\sC \triangleq \sC_1 \times \sC_2$ be the set of feasible gains.
For $x \in \R$, let $\sA(x) \triangleq \{u \in \R: c_{x, \iota}x + c_{u, \iota}u \le 0, \iota = 1, \ldots, n_c\}$ be the feasible action set.
Since $c_{u, \iota} > 0$, each constraint reads $u \le \kappa_{\iota} x$, giving $\sA(x) = (-\infty, \bar{\kappa}_1 x]$ for $x > 0$, $\sA(x) = (-\infty, \bar{\kappa}_2 x]$ for $x < 0$, and $\sA(0) = (-\infty, 0]$.
For $\mu_{\bK}$, the positive- and negative-state bounds are equivalent to $K_1 \le \bar{\kappa}_1$ and $K_2 \ge \bar{\kappa}_2$, respectively, since division by $x < 0$ reverses the inequality.
At $x = 0$, $\mu_{\bK}(0) = 0 \in \sA(0)$, thus
\begin{equation}\label{eq_constraint_states}
    \begin{gathered}
        c_{x, \iota} x + c_{u,\iota} \mu_{\bK}(x) \le 0, \quad \forall x\in\R,\; \forall \iota \;\; \iff \;\; \bK \in \sC.
    \end{gathered}
\end{equation}

If $\bK \in \sC$, \eqref{eq_constraint_states} gives feasibility along every trajectory.
Conversely, $m_1, m_2 {>}0$ imply positive probability of both signs of $x_0$, so the almost-sure constraints at $t=0$ give $K_1\le\bar\kappa_1$ and $K_2\ge\bar\kappa_2$, hence $\bK\in\sC$.
Thus $\mu_{\bK}$ is admissible exactly when $\bK \in \sC \cap \sD$.
In the unconstrained case, omit the state--input inequalities and set $\sA(x) = \sC_1 = \sC_2= \R$ for all $x$, so $\sC = \R^2$.

\begin{remark} \label{rem}
We allow arbitrary input coefficients $c_{u,\iota} \in \R$.
Feasibility for both state signs requires $c_{x,\iota} + c_{u,\iota}K_1 \le 0 \le c_{x,\iota} + c_{u,\iota}K_2$ for every $\iota$.
Thus, under feasibility, $c_{u,\iota}=0$ forces $c_{x,\iota}=0$, so such constraints can be removed, and mixed signs among the remaining input coefficients force $K_1=K_2$, leaving at most one feasible gain pair.
Apart from unconstrained, infeasible, and singleton cases, all remaining input coefficients therefore have the same sign.
If they are negative, the reparameterization $u=-u'$, $b'=-b$, and $c'_{u,\iota}=-c_{u,\iota}>0$ preserves feasibility and the quadratic cost, so assuming $c_{u,\iota}>0$ entails no loss of generality.
\end{remark}

\begin{assumption}\label{assump_initial_distribution}
    The distribution of initial states $\cX_0$ satisfies $0{<}m_{i} \triangleq \E \left[ x_0^2 \ind{\{x_0 \in \sX_i \}} \right] {<} \infty$ for $i \in \{1,2\}$ and $x_0 {\sim} \cX_0$.
\end{assumption}

\begin{assumption}\label{assump_stabilizing_controller}
    There exists a feasible gain with finite cost, i.e.,  $\sC \cap \sD \neq \emptyset$.
\end{assumption}

\subsection{Residual ReLU Controller} \label{sec_residual_relu_controller}

Let $\pi_{\theta}$ be a one-hidden-layer bias-free ReLU network with $m$ neurons and parameters $\theta {=} [\bw^{\top}\ \bv^{\top}]^{\top}$, where $\bw {\in} \R^{m}$ are the input weights and $\bv {\in} \R^{m}$ are the output weights such that $\pi_{\theta}(x) \triangleq \sum_{j=1}^{m} v_j [w_jx]_{+}$.
Let $\sI \triangleq \{1, 2, \dots, m \}$, $\sI_{1} \triangleq \{j {\in} \sI : w_j {\ge} 0 \}$, and $\sI_{2} \triangleq \{j {\in} \sI: w_j {<} 0 \}$.
Grouping neurons by the sign of $w_j$ gives $\pi_\theta(x)=R_{1,\theta}x\ind{\{x\in\sX_1\}}+R_{2,\theta}x\ind{\{x\in\sX_2\}}$ where $R_{i,\theta} \triangleq \sum_{j \in \sI_i} v_j w_j$ for $i \in \{1, 2\}$.
Let $\bR_{\theta} {\triangleq} (R_{1,\theta},R_{2,\theta})$ be the ReLU gains.
Fix a baseline gain $\bK^0 {\triangleq} (K_1^0, K_2^0) \in \R^2$ and use $\pi_{\theta}$ as a correction to the controller $\mu_{\bK^0}$.

Define the effective gains $\bK_{\theta} \triangleq (K_{1,\theta}, K_{2,\theta})$ and $K_{i,\theta} \triangleq K_{i}^0 + R_{i,\theta}$.
Then $\mu_{\bK_{\theta}}(x) = \mu_{\bK^0}(x) + \pi_{\theta}(x)$, with $\bK^0$ fixed and only $\theta$ trained.
By \eqref{eq_constraint_states} and the definition of $\sD$, $\mu_{\bK_{\theta}}$ is admissible if and only if $\bK_{\theta} \in \sC \cap \sD$.
For $m \ge 2$, every $\bK \in \R^2$ is attained by some $\theta$. Therefore, we solve
\begin{equation}\label{eq_control_problem_theta}
    \min_{\theta\in\R^{2m}} \; \cJ(\bK_{\theta}) \quad \st \quad \bK_{\theta} \in \sC\cap\sD.
\end{equation}

\subsection{Training Dynamics and Initialization}
\label{sec_training_setup}

Training time $\tau \ge 0$ is continuous and distinct from the system's time index $t$; $\dot{(\cdot)}$ denotes differentiation with respect to $\tau$.
Let $\theta(\tau) = [w(\tau)^{\top} v(\tau)^{\top}]^{\top}$ and $\theta_0\triangleq\theta(0)$, with initial entries $w_{j,0}$ and $v_{j,0}$.
Let $\sI_{1,\tau} \triangleq \{j {\in} \sI : w_j(\tau) \ge 0\}$ and $\sI_{2,\tau} \triangleq \{j{\in}\sI : w_j(\tau)<0\}$ be the activation groups at time $\tau$, with initial groups $\sI_{1,0}$ and $\sI_{2,0}$.
For $\tau \ge 0$ and $i \in \{1,2\}$, let
\begin{equation} \label{eq_general_residual_masses}
  \hspace{-0.1cm}  R_i(\tau) {\triangleq} \smashoperator{\sum_{j \in \sI_{i,0}}} v_j(\tau)\,w_j(\tau), \;\;
    \cG_i(\tau) {\triangleq} \smashoperator{\sum_{j \in \sI_{i,0}}} \big(w_j(\tau)^2 {+} v_j(\tau)^2\big)
\end{equation}
be the ReLU gains and gain masses (the squared weight norm) of the activation groups $\sI_{i,0}$.
Let
\begin{equation} \label{eq_frozen_gains}
    K_i(\tau) \triangleq K_i^0 + R_i(\tau), \qquad \bK(\tau) \triangleq \big(K_1(\tau), K_2(\tau)\big),
\end{equation}
be the gains with the groups frozen at $\theta_0$.
When $\sI_{i,\tau}=\sI_{i,0}$ for $i\in\{1,2\}$, $R_i(\tau)=R_{i,\theta(\tau)}$ and $\bK(\tau)=\bK_{\theta(\tau)}$.
For $i \in \{1,2\}$, define the constant
\begin{equation} \label{eq_initial_quantities}
    \nu_i \triangleq \sqrt{\cG_i(0)^2 - 4R_i(0)^2}.
\end{equation}
    Since $\cG_i(0)\pm2R_i(0)=\sum_{j\in\sI_{i,0}}(w_{j,0}\pm v_{j,0})^2\ge0$, $\nu_i$ is well defined for every $\theta_0$.

\begin{assumption} \label{assump_initial_parameters}
    The initial parameters $\theta_0$ satisfy
    \begin{enumerate}[label=(\alph*),itemsep=1pt, parsep=-1pt, topsep=-0pt, partopsep=-1pt]
        \item $\sI_{1,0}$ and $\sI_{2,0}$ are nonempty;
        \item $\alpha_j^2 \triangleq w_{j,0}^2 - v_{j,0}^2 > 0$ for every $j \in \sI$.
    \end{enumerate}
\end{assumption}
For bias-free shallow ReLU networks with scalar input and output, gradient flow preserves the per-neuron quantity $w_j^2-v_j^2$~\citep{maennel2018gradient,wu2025loss}; we call this \textit{the invariant of the neuron}.
For scalar-output shallow ReLU networks trained with empirical squared loss, saddle points approachable in the vanishing-initialization limit contain a neuron whose input and output weights are zero~\citep[Corollary~4.6]{wu2025loss}.
For the dynamics considered here, Assumption~\ref{assump_initial_parameters}(b) and Lemma~\ref{lem_group_flow} give $w_j(\tau)^2 \ge \alpha_j^2 > 0$, excluding such zero-neuron configurations and preserving the activation groups.

Condition \emph{(b)} gives $w_{j,0} \neq 0$ for every $j$, so $\sI_{1,0} = \{j : w_{j,0} > 0\}$ and $\sI_{2,0} = \{j : w_{j,0} < 0\}$.
Any initialization with $v_{j,0} = 0$ and $w_{j,0} \neq 0$ for all $j$ satisfies \emph{(b)}, and \emph{(a)} then requires at least one positive and one negative $w_{j,0}$.
The constant $\nu_i$ is positive under Assumption~\ref{assump_initial_parameters}: by Cauchy--Schwarz, $\nu_i \ge \sum_{j \in \sI_{i,0}} \alpha_j^2 > 0$.

\subsection{Main Results}
\label{sec_main_results}

Let $g \triangleq (g_1, g_2) = (\frac{\partial \cJ}{\partial K_1}(\bK),  \frac{\partial \cJ}{\partial K_2}(\bK))$ be the gradient of $\cJ$ on $\sD$, where $\cJ$ is $\cC^1$ (Lemma~\ref{lem_gradient}).
A gain $\bK \in \sC \cap \sD$ satisfies the \emph{KKT conditions} if
\begin{equation} \label{eq_kkt_conditions}
    0 \in g_{i}(\bK) + N_{\sC_{i}} (K_{i}), \qquad i \in \{1, 2\},
\end{equation}
where $N_{\sC_i}(K_i) \triangleq \{v \in \R : v(z - K_i) \le 0 \ \forall z \in \sC_i\}$ is the normal cone.
At a KKT point, $g_1 {=} 0$ if $K_1 < \bar{\kappa}_1$ and $g_1 \le 0$ if $K_1 = \bar{\kappa}_1$; $g_2 {=} 0$ if $K_2 > \bar{\kappa}_2$ and $g_2 \ge 0$ if $K_2 = \bar{\kappa}_2$.

First, the next theorem shows that the constrained Problem \eqref{eq_gain_const_problem} has a unique KKT point with finite cost, whose controller is optimal among all admissible controllers.

\begin{theorem} \label{thm_kkt_minimizer}
    Let Assumptions~\ref{assump_initial_distribution} and~\ref{assump_stabilizing_controller} hold. Then there is a unique $\bK^{\star} \in \sC \cap \sD$ satisfying \eqref{eq_kkt_conditions}, i.e., it is the unique minimizer of $\cJ$ over $\sC$, and $\mu_{\bK^{\star}}$ is an admissible controller with minimal cost.
\end{theorem}

We next show that the projected weight flow induces a projected mirror flow and converges exponentially.

\begin{definition}[Projected Mirror Flow]\label{def_projected_mirror_flow}
    Let $\cO \subseteq \R^n$ be open, $C \subseteq \R^n$ be closed and convex, $F \in \cC^1(\cO)$, and $\Psi \in \cC^2(\cO)$ with $\nabla^2 \Psi \succ 0$.
    A locally absolutely continuous curve $z:[0,T) \to C \cap \cO$ is a \emph{projected mirror flow} of $F$ with potential $\Psi$ if $\frac{d}{d\tau}\nabla\Psi(z) + \nabla F(z) + N_C(z) \ni 0$ almost everywhere, where $N_C$ is the normal cone to $C$.
    For $C = \R^n$, this reduces to the ordinary mirror flow $\frac{d}{d\tau} \nabla \Psi(z) = -\nabla F(z)$.
\end{definition}

For $\nu>0$, define the hypentropy potential~\citep{ghai2020exponentiated} $\Psi_\nu:\R\to\R$ by
\begin{equation}\label{eq_psi_function}
    \Psi_\nu(R)\triangleq\frac{R}{2}\arsinh\Big(\frac{2R}{\nu}\Big)-\frac{1}{4}\sqrt{\nu^2+4R^2}+\frac{\nu}{4}.
\end{equation}
For $i \in \{1,2\}$, define the dual coordinate $y_i \triangleq \Psi_{\nu_i}'(R_i)$ and the inverse gain map $\widehat{K}_i(y_i) \triangleq K_i^0 + \frac{\nu_i}{2}\sinh(2y_i)$, and write $\widehat{\bK}(\by) \triangleq (\widehat{K}_1(y_1), \widehat{K}_2(y_2))$.
The initial coordinates $y_{i,0}$ and, in the constrained case, the boundary coordinates $\bar y_i$ are
\begin{equation}\label{eq_mirror_coordinates}
   \hspace{-0.2cm} y_{i,0} \triangleq \frac{1}{2} \arsinh\!\left(\frac{2R_i(0)}{\nu_i}\right)\!\!,
    \ 
    \bar{y}_i \triangleq \frac{1}{2} \arsinh\!\left(\frac{2(\bar{\kappa}_i {-} K_i^0)}{\nu_i}\right)\!\!.
\end{equation}
In the constrained problem where $\bK \in \sC \cap \sD$, let
\begin{equation} \label{eq_h_def} 
    \begin{gathered}
        h_1(\bK) \triangleq g_1(\bK) \; \ind{\{K_1 < \bar{\kappa}_1\}} + [g_1(\bK)]_{+} \; \ind{\{K_1 = \bar{\kappa}_1\}}, \\
        h_2(\bK) \triangleq g_2(\bK) \; \ind{\{K_2 > \bar{\kappa}_2\}} - [g_2(\bK)]_{-} \; \ind{\{K_2 = \bar{\kappa}_2\}}.
    \end{gathered}
\end{equation}

The \emph{projected weight flow} is
\begin{equation} \label{eq_projected_weight_flow}
    \dot{w}_j = -v_j\, h_i(\bK(\tau)), \qquad \dot{v}_j = -w_j\, h_i(\bK(\tau)),
\end{equation}
for $j \in \sI_{i,0}$, $i \in \{1,2\}$, and $\theta(0) = \theta_0$.
A \emph{solution} of~\eqref{eq_projected_weight_flow} on $[0,T)$ is a locally absolutely continuous map $\theta:[0,T)\to\R^{2m}$ satisfying $\theta(0)=\theta_0$, $\bK(\tau)\in\sC\cap\sD$ for every $\tau\in[0,T)$, and \eqref{eq_projected_weight_flow} for almost every $\tau\in[0,T)$.

\begin{theorem}\label{thm_gain_dynamics}
    Let Assumptions~\ref{assump_initial_distribution}-\ref{assump_initial_parameters} hold, and \mbox{$\bK_{\theta_0} \in \sC\cap\sD$}.
    Then, the projected weight flow \eqref{eq_projected_weight_flow} has a unique global locally absolutely continuous solution $\theta: [0,\infty) \to \R^{2m}$.
    Moreover, the following statements hold for $i \in \{1,2\}$, with algebraic identities valid for every $\tau \ge 0$ and differential identities valid almost everywhere:
    \begin{enumerate}[label=(\alph*),leftmargin=1.7em,itemsep=1pt,parsep=-1pt,topsep=-0pt,partopsep=-1pt]
        \item For every $j \in \sI$, $w_j^2(\tau) {-} v_j^2(\tau) = \alpha_j^2$ and $\sign w_j(\tau) = \sign w_j (0)$.
        Consequently, $\bK(\tau) = \bK_{\theta(\tau)} \in \sC \cap \sD$.

        \item The residual gains and masses satisfy:
        \begin{equation}
            \dot{R}_i = -\cG_i h_i(\bK), \;\;\;  \dot{\cG}_i = -4R_i h_i(\bK), \;\;\; \cG_i^2 - 4R_i^2 = \nu_i^2,
        \end{equation}
        Consequently,
        \begin{equation}\label{eq_gain_flow}
            \dot{K}_i = -\sqrt{\nu_i^2 + 4(K_i - K_i^0)^2} \; h_i(\bK).
        \end{equation}

        \item The residual vector $\bR = \bK - \bK^0$ is a projected mirror flow of $F(\bR) \triangleq \cJ(\bK^0 + \bR)$ on the open set $\{\bR : \bK^0 + \bR \in \sD\}$, constrained to $\{\bR: \bK^0 + \bR \in \sC\}$, with potential $\Psi(\bR) \triangleq \Psi_{\nu_1}(R_1)+\Psi_{\nu_2}(R_2)$ and $\nabla^2\Psi(\bR) = \diag(1/\cG_1, 1/\cG_2)$, where its dual coordinates satisfy:
        \begin{align}\label{eq:reduced_mirror_dual}
            \dot{y}_i = -h_i(\bK).
        \end{align}

        \item The cost is locally absolutely continuous and satisfies
        \begin{equation}
            \frac{d}{d\tau}\cJ(\bK_\theta)
            =-\sum_{i=1}^2\cG_i h_i(\bK)^2
            =-\|\dot\theta\|^2 \le 0.
        \end{equation}
    \end{enumerate}
\end{theorem}

Theorem~\ref{thm_gain_dynamics} reduces the projected weight dynamics \eqref{eq_projected_weight_flow} to the two-dimensional dual system \eqref{eq:reduced_mirror_dual}.
The residual gains and masses are recovered as $R_i=\frac{\nu_i}{2}\sinh(2y_i)$ and $\cG_i=\nu_i\cosh(2y_i)$.
\begin{corollary}\label{cor_unconstrained_gain_dynamics}
    Let Assumptions~\ref{assump_initial_distribution}-\ref{assump_initial_parameters} hold and $\bK_{\theta_0}\in\sD$, with $\sC=\R^2$. The parameter gradient flow
    \begin{equation}\label{eq_relu_gradient_flow}
        \dot\theta=-\nabla_\theta\cJ(\bK_\theta),
        \qquad \theta(0)=\theta_0,
    \end{equation}
    has a unique global solution satisfying all the conclusions of Theorem~\ref{thm_gain_dynamics} with $h{=}g$.
    In particular, $\bR$ is an ordinary mirror flow of $F$ with potential $\Psi$, and $\dot y_i=-g_i(\bK)$.
\end{corollary}
Next, we leverage the geometry of the problem to show the convergence properties of the projected weight flow~\eqref{eq_projected_weight_flow}.
Let $\beta\triangleq r+\gamma b^2q$, $\cJ^\star\triangleq\cJ(\bK^\star)$, and $\Delta(\bK)\triangleq\cJ(\bK)-\cJ^\star$.
Denote by $d_i^\star\triangleq d_i(\bK^\star)$ the discounted occupancies under the optimal controller, defined in~\eqref{eq_occupancy}.

\begin{theorem}\label{thm_weight_realization}
    Let Assumptions~\ref{assump_initial_distribution}--\ref{assump_initial_parameters} hold and $\bK_{\theta_0} \in \sC \cap \sD$.
    Let $\theta$ be the solution of~\eqref{eq_projected_weight_flow} and $\bK^{\star}$ be the unique optimal gain from Theorem~\ref{thm_kkt_minimizer}.
    Define $\Delta_{\tau} \triangleq \Delta(\bK_{\theta(\tau)})$ and
    \begin{equation}
        \lambda \triangleq 4 \beta \min_{i\in\{1,2\}} \frac{\nu_i m_i^2}{d_i^{\star}} > 0.
    \end{equation}
    Then, $ \exists \theta^{\star}$ with $\bK_{\theta^{\star}} = \bK^{\star}$ such that, for every $\tau \ge 0$,
    \begin{equation}
        \begin{gathered}
            0\le\Delta_\tau
            \le \Delta_0 e^{-\lambda\tau}, \quad
            \|\bK(\tau)-\bK^\star\|^2
            \le \frac{\Delta_\tau}{\beta\min_i m_i},\\
            \|\theta(\tau)-\theta^\star\|^2
            \le \frac{\Delta_\tau}{\beta\min_i(m_i\nu_i)}.
        \end{gathered}
    \end{equation}
    Consequently, $\cJ(\bK(\tau))\downarrow\cJ^\star$, and the gains and weights converge exponentially with rate at least $\lambda/2$.
    The limit $\theta^\star$ is a global minimizer of~\eqref{eq_control_problem_theta}, and $\mu_{\bK_{\theta^\star}}$ is optimal among all admissible controllers.
\end{theorem}

\begin{corollary}\label{cor_unconstrained_convergence}
    Let Assumptions~\ref{assump_initial_distribution}-\ref{assump_initial_parameters} hold and $\bK_{\theta_0}\in\sD$, with $\sC=\R^2$. Then, the solution of~\eqref{eq_relu_gradient_flow} satisfies the exponential convergence bounds and optimality conclusions of Theorem~\ref{thm_weight_realization}.
\end{corollary}

The optimal gain pair $\bK^\star$ is independent of the initialization, while the limiting weights $\theta^\star$ may depend on it.
Moreover, the guaranteed convergence rate $\lambda$ depends on the initialization only through the constants $\nu_i$.

Finally, we consider~\eqref{eq_control_problem_theta} in the model-free setting with known constraint coefficients.

\begin{algorithm}[htbp]
\caption{Model-Free Projected Mirror Policy Gradient}
\label{alg_model_free}
\small
\begin{algorithmic}[1]
\Input $\theta_0$, $\bK^0$, $\bar\kappa_{\{1, 2\}}$, and schedules $\eta_k,\sigma_k>0$, $N_k,H_k\in\mathbb N_{\ge1}$
\State Obtain $\by_{0}$ and $\bar{\by}$ from \eqref{eq_mirror_coordinates}, $\bP_0 = \Eval(\widetilde{f}(\widehat{\bK}(\by_0)), \widetilde{M}(\widehat{\bK}(\by_0)))$
    \For{$k=0,1,\ldots$}
    \State
        $\displaystyle
        \widehat{\bg}_k = \frac{1}{N_k} \sum_{n=1}^{N_k}
        \widehat{\bg}^{(n)}(\widehat{\bK}(\by_k); \sigma_k, H_k)$ from~\eqref{eq_mf_gradient_sample}.

    \State $\displaystyle
        \begin{array}[t]{@{}r@{\;}c@{\;}l@{}l@{}}
            \widetilde y_{1,k}& = & \min &\{y_{1,k} - \eta_k \widehat{g}_{1, k}, \bar{y}_1\}\\
            \widetilde y_{2,k}& = & \max &\{y_{2,k} - \eta_k \widehat{g}_{2, k}, \bar{y}_2\}
        \end{array}$ \hspace{82pt} \mfeqtag{eq_mf_dual_step}

        \If{$\cT (\widetilde{f}(\widehat{\bK}(\widetilde{\by}_k)), \widetilde{M}(\widehat{\bK}(\widetilde{\by}_k)), \bP_k) \le \bP_k$} 
            \State $(\by_{k+1}, \bP_{k+1}) = (\;\widetilde{\by}_k,\; \Eval(\widetilde{f}(\widehat{\bK}(\widetilde{\by}_k)), \widetilde{M}(\widehat{\bK}(\widetilde{\by}_k)))\;)$ 
            \Else
            \State $(\by_{k+1}, \bP_{k+1}) = (\by_k, \bP_k)$
        \EndIf 
        \For{$i \in \{1,2\}$}
         \State $\delta_{i,k} = y_{i,k+1}-y_{i,k}$
        \For{$j \in \sI_{i,0}$}
            \State $\displaystyle
            \begin{bmatrix}w_{j, k+1}\\v_{j, k+1}\end{bmatrix}
            =\begin{bmatrix}
                \cosh\delta_{i,k} & \sinh\delta_{i,k}\\
                \sinh\delta_{i,k} & \cosh\delta_{i,k}
           \end{bmatrix}
           \begin{bmatrix}w_{j, k}\\v_{j, k}\end{bmatrix}$ \hspace{11pt}\mfeqtag{eq_mf_lift}
        \EndFor
        \EndFor
    \EndFor
\end{algorithmic}
\end{algorithm}

\noindent\textbf{Exact Policy Evaluation.}
From Assumption~\ref{assump_initial_distribution}, the distribution $\cX_0$ generates positive and negative initial states ($\Prob_{\cX_0}(x_0 > 0),  \Prob_{\cX_0}(x_0 < 0)> 0$).
For any $\bK\in\sC$, use independent samples (resets) from $\cX_0$ to obtain $x_1>0$ and $x_2<0$. For $i \in \{1, 2\}$, apply $u_i=K_i x_i$, observe the cost $\ell_i$ and next state $x_i'$, and normalize $z_i=x_i'/|x_i|$. Set
\begin{equation}\label{eq_mf_measurements}
 \widetilde{f}_i(\bK) = \frac{\ell_i}{x_i^2}, \qquad
 \widetilde{M}(\bK)=
 \begin{bmatrix}
   [z_1]_+^2 & [z_1]_-^2\\
   [z_2]_+^2 & [z_2]_-^2
 \end{bmatrix}.
\end{equation}
Define $\cT$ for $(\widetilde{f}, \widetilde{M}, \bP)$ at $\bK \in \sC$, and $\Eval$ for $(\widetilde{f}, \widetilde{M})$ at $\bK \in \sC \cap \sD$ by
\begin{equation}
    \begin{aligned}
        \cT(\widetilde{f}, \widetilde{M},\bP) & \triangleq \widetilde{f} + \gamma \widetilde{M}\bP,
        \quad
        \Eval(\widetilde{f}, \widetilde{M}) \triangleq(I - \gamma \widetilde{M})^{-1} \widetilde{f}.
    \end{aligned}
\end{equation}
With $\bP=\bP_k>0$, the component-wise Bellman test $\cT(\widetilde f,\widetilde M,\bP)\le\bP$ ensures that each accepted gain lies in $\sD$ and has value vector at most $\bP$.
The test and accepted update reuse the same measurements at the candidate gain.

\medskip
\noindent\textbf{One-Sample Gradient Estimator.}
For $\bK \in \sC$, $0 < \gamma < 1$, $\sigma > 0$, and $H \in \N_{\ge1}$, define $\widehat{\bg}(\bK; \sigma, H)$ by the following rollout.
Draw $\ft \sim \Geom(1 - \gamma)$ with $\ft \in \{0, 1, \ldots\}$, $Z \sim \Unif\{0, 1, 2\}$, and $x_0 \sim \cX_0$ independently. Follow $\mu_{\bK}$ for $\ft$ steps, then apply $u_{\ft}=\mu_{\bK}(x_{\ft})-\sigma Z\lvert x_{\ft}\rvert$ once and follow $\mu_{\bK}$ for $H - 1$ further steps. Set
\begin{equation}\label{eq_mf_gradient_sample}
    \begin{aligned}
        \widehat{Q}
        &
        = \ell(x_{\ft}, u_{\ft})
        + \sum_{h=1}^{H-1} \gamma^h \ell\bigl(x_{\ft + h}, \mu_{\bK}(x_{\ft+h})\bigr),
        \\
        \widehat{\bg}
        &
        = \frac{\chi(Z) \widehat{Q}}{(1 - \gamma) \sigma}
        \begin{bmatrix}
            \ind{\{x_{\ft} \ge 0\}}\\
            -\ind{\{x_{\ft} < 0\}}
        \end{bmatrix},
    \end{aligned}
\end{equation}
where $\chi(0) \triangleq 9/2$, $\chi(1) \triangleq -6$, and $\chi(2) \triangleq 3/2$.
The superscript $(n)$ in line 3 of Algorithm~\ref{alg_model_free} denotes a fresh independent repetition of this experiment.
The proposal~\eqref{eq_mf_gradient_sample} is finite almost surely on $\sC$.
We interpret it as a gradient estimator only on $\sC \cap \sD$, where it is integrable.
Indeed, homogeneity gives $\widehat{Q} \le c(\bK, \sigma, H) x_{\ft}^2$, while geometric sampling gives $\E[x_{\ft}^2] \le (1 - \gamma) \cJ(\bK)/q$.
Note that bias can arise from truncation or when different values of $Z$ yield next states of opposite signs. The next theorem establishes almost-sure convergence via Bellman acceptance, with a positive probability of descent away from optimality.

\begin{theorem}\label{thm_model_free}
Let Assumptions~\ref{assump_initial_distribution}--\ref{assump_initial_parameters} hold, $\bK_{\theta_0}\in\sC\cap\sD$, and $0 < \gamma < 1$. Consider deterministic sequences $\eta_k,\sigma_k>0$ and $N_k,H_k\in\N_{\ge1}$ satisfying, for some $\bar\sigma{<}\infty$ and $N_{\max}{<}\infty$,
\begin{equation}\label{eq_mf_schedules}
    \begin{gathered}
        0<\sigma_k\le\bar\sigma,\quad 1\le N_k\le N_{\max}, \quad
        \frac{\eta_k}{\sigma_k} \to 0,\quad
        \sum_k\frac{\eta_k}{\sigma_k}=\infty.
    \end{gathered}
\end{equation}
Then, the sequence $\{\theta_k\}$ generated by Algorithm~\ref{alg_model_free} is well defined almost surely and satisfies the following properties:
\begin{enumerate}[label=(\alph*),leftmargin=1.7em,itemsep=1pt,parsep=-1pt,topsep=-0pt,partopsep=-1pt]
    \item All applied actions, including exploration and validation, are feasible.
    
    \item Each $\bK_k=\bK_{\theta_k}$ belongs to $\sC\cap\sD$, and $\bP(\bK_{k+1})\le\bP(\bK_k)$ component-wise.
    Hence, $\cJ(\bK_{k+1})\le\cJ(\bK_k)$.
    
    \item The invariant is preserved for all neurons, i.e., $w_{j,k}^2-v_{j,k}^2=\alpha_j^2$ and $\sign w_{j,k}=\sign w_{j,0}$ for $j\in \sI$.

    \item Convergence to the optimal controller happens almost surely, i.e., $\theta_k {\to} \theta^\star$, $\bK_k {\to} \bK^\star$, $\cJ(\bK_k) {\downarrow} \cJ^{\star}$, and $\theta^\star$ is the limit in Theorem~\ref{thm_weight_realization} from the same initialization.
\end{enumerate}
\end{theorem}

\section{Controller-Level Analysis}
\label{section_controller_level_analysis}

This section proves Theorem~\ref{thm_kkt_minimizer} and also presents the controller-level properties used in the subsequent analysis. For $\mu$, let $\cJ_{\mu}(x_0) {\triangleq} \sum_{t = 0}^{\infty} \gamma^t \ell(x_t, \mu(x_t)) \in [0,\infty]$ denote its trajectory cost starting from $x_0$.
Write $\cJ_{\bK} {\triangleq} \cJ_{\mu_{\bK}}$ and define
\begin{equation}
    \phi_{\{1,2\}}(\zeta) \triangleq \big([a+b\zeta]_{\{+,-\}}^2, \, [a+b\zeta]_{\{-,+\}}^2\big)^{\top},
\end{equation}
with $M(\bK) {\triangleq} [\phi_1(K_1)\; \phi_2(K_2)]^{\top}$, whose $i$-th row is $\phi_i(K_i)^{\top}$.
Set $a_i \triangleq a + bK_i$, $f(\bK) \triangleq (q + r K_1^2,\, q + r K_2^2)^{\top}$, and $\mbm \triangleq (m_1, m_2)^{\top}$.
Along the trajectory of $\mu_{\bK}$ from $x_0$, let
\begin{equation}
    s_t(x_0)\triangleq\big(x_t^2\ind{\{x_t\in\sX_1\}},\,x_t^2\ind{\{x_t\in\sX_2\}}\big)^{\top}.
\end{equation}
The next lemma characterizes $\cJ_{\bK}(x_0)$ and $\cJ(\bK)$. 
\begin{lemma}\label{lem_finite_cost}
Let Assumption~\ref{assump_initial_distribution} hold, and fix $\bK \in \R^2$ with $M = M(\bK)$ and $f = f(\bK)$.
Then:
\begin{enumerate}[label=(\alph*),left=1pt, leftmargin=1.7em,itemsep=1pt, parsep=-1pt, topsep=-0pt, partopsep=-1pt]
    \item For all $t \ge 0$ and $x_0 \in \R$, $s_{t+1}(x_0) = M^{\top} s_t(x_0)$, and
    {\small
        \begin{equation}
            \cJ_{\bK}(x_0){=}\sum_{t = 0}^{\infty} s_0(x_0)^{\top}(\gamma M)^t f, 
            \quad
            \cJ(\bK){=}\sum_{t = 0}^{\infty} \mbm^{\top}(\gamma M)^t f, 
        \end{equation}
    }
    as nonnegative series in $[0,\infty]$.
    
    \item $\cJ(\bK) < \infty$ if and only if $\rho(\gamma M) < 1$.
    Thus $\sD = \{\bK \in \R^2: \rho(\gamma M(\bK)) < 1\}$ is open.
    
    \item $\cJ$ is lower semicontinuous on $\R^2$.
    
    \item For every $c < \infty$, the sublevel set $\{\bK \in \R^2: \cJ(\bK) \le c\}$ is compact and contained in $\sD$.
\end{enumerate}
\end{lemma}

\textit{Proof:} \emph{(a)} The sign of $a_i x_t$ gives $s_{t+1} = M^{\top} s_t$; at $x_t = 0$, both sides vanish.
Since $\ell(x_t, \mu_{\bK}(x_t)) = f^{\top} s_t(x_0)$ and $\E[s_0(x_0)] = \mbm$, iteration and Tonelli's theorem give the cost formulas.

\emph{(b)} If $\rho(\gamma M) < 1$, the Neumann series converges.
Otherwise, Perron--Frobenius gives $v \ge 0$, $v \ne 0$, with $v^{\top} M = \rho(M) v^{\top}$.
Choose $\varepsilon > 0$ such that $\mbm \ge \varepsilon v$.
Then
\begin{equation}
    \mbm^{\top} (\gamma M)^t f \ge \varepsilon \rho(\gamma M)^t v^{\top}f.
\end{equation}
Since $f {\ge} q \mathbf{1} {>} 0$ and $\rho(\gamma M) {\ge} 1$, the cost series diverges.
Continuity of $M$ and the spectral radius give openness of~$\sD$.

\emph{(c)} The finite sums $\cJ_n(\bK) \triangleq \mbm^{\top} \sum_{t=0}^{n-1}(\gamma M(\bK))^t f(\bK)$ are continuous and increase to $\cJ$; hence $\cJ$ is lower semicontinuous.

\emph{(d)} The initial input cost gives $\cJ(\bK) {\ge} r(m_1 K_1^2 {+} m_2 K_2^2)$.
Since $m_1, m_2 > 0$, finite sublevels are bounded and closed by (c), hence compact, and lie in $\sD$ by its definition.~\hfill$\blacksquare$

Let Assumption~\ref{assump_initial_distribution} hold and fix $\bK \in \sD$.
By Lemma~\ref{lem_finite_cost}(a)--(b), the system $\bP = f(\bK) + \gamma M(\bK) \bP$ has the unique solution $\bP = (I-\gamma M)^{-1}f = \sum_{t \ge 0} (\gamma M)^t f \ge f > 0$.
The same lemma gives, for every $x \in \R$,
\begin{equation}\label{eq_cost_closed_form}
    \cJ_{\bK}(x) = P_1[x]_{+}^2 + P_2[x]_{-}^2.
\end{equation}
Thus $\cJ(\bK) = \mbm^\top \bP$.
Since $P_i \ge q$, \eqref{eq_cost_closed_form} implies that $x \mapsto \cJ_{\bK}(x) - qx^2$ is convex and $\cC^1$.
Consequently, the state-action value function $Q_{\bK}(x,u) \triangleq \ell(x,u) + \gamma \cJ_{\bK}(ax + bu)$ is $\cC^1$ in $(x,u)$ and $2\beta$-strongly convex in $u$, since $\ell(x,u) + \gamma q(ax + bu)^2 - \beta u^2$ is affine in $u$.
Moreover, define $\Upsilon_{\bK, i}(\zeta) \triangleq q + r \zeta^2 + \gamma \phi_i(\zeta)^{\top} \bP$.
Then
\begin{equation}\label{eq_Q_upsilon}
    \begin{gathered}
        Q_{\bK}(x, \zeta x) = \Upsilon_{\bK, i}(\zeta) x^2 \;\;(x \in \sX_i), \;\;
        P_i = \Upsilon_{\bK, i}(K_i).
    \end{gathered}
\end{equation}
In particular, we have $\Upsilon_{\bK,1}(\zeta)=Q_{\bK}(1,\zeta)$ and $\Upsilon_{\bK,2}(\zeta)=Q_{\bK}(-1,-\zeta)$, so each is $\cC^1$ and $2\beta$-strongly convex.
Additionally, define the discounted occupancies
\begin{equation}\label{eq_occupancy}
    \begin{aligned}
        \bd(\bK) & \triangleq (I-\gamma M^{\top})^{-1} \mbm = \sum_{t \ge 0}(\gamma M^{\top})^t \mbm,\\
        d_i(\bK) & = \E \sum_{t \ge 0} \gamma^t x_t^2 \ind{\{x_t \in \sX_i\}} \ge m_i > 0,
    \end{aligned}
\end{equation}
where the second identity follows from Lemma~\ref{lem_finite_cost}(a) and Tonelli's theorem. Using these terms, the next lemma states that the partial derivatives of $\cJ$ with respect to $K_{\{1, 2\}}$ are well-defined. 

\begin{lemma}\label{lem_gradient}
Let Assumption~\ref{assump_initial_distribution} hold. Then
the maps $\cJ$, $\bP$, and $\bd$ are $\cC^1$ on $\sD$, and
\begin{equation}
    g_i(\bK) = \frac{\partial \cJ}{\partial K_i}(\bK) = d_i(\bK) \Upsilon_{\bK, i}'(K_i), \qquad i \in \{1, 2\},
\end{equation}
where the prime differentiates $\zeta \mapsto \Upsilon_{\bK, i}(\zeta)$ with $\bK$ fixed.
Explicitly,
\begin{equation}
    \begin{aligned}
        \Upsilon_{\bK, 1}'(K_1) & = 2r K_1 + 2\gamma b \big(P_1[a_1]_{+} - P_2[a_1]_{-}\big),\\
        \Upsilon_{\bK, 2}'(K_2) & = 2r K_2 + 2\gamma b \big(P_2[a_2]_{+} - P_1[a_2]_{-}\big).
    \end{aligned}
\end{equation}
Moreover, each $g_i$ is locally Lipschitz on $\sD$.
\end{lemma}

\textit{Proof:}
The maps $M$ and $f$ are $\cC^1$, and $I-\gamma M$ is invertible on the open set $\sD$.
The formulas for $\bP$, $\bd$, and $\cJ = \mbm^{\top} \bP$ therefore give their $\cC^1$ regularity.
Since $K_i$ enters only the $i$-th entry of $f$ and the $i$-th row of $M$, differentiation yields
\begin{equation}
        (I - \gamma M) \partial_{K_i} \bP = \big(2r K_i + \gamma \phi_i'(K_i)^{\top} \bP\big) \be_i = \Upsilon_{\bK, i}'(K_i) \be_i.
\end{equation}
Multiplication by $\bd^{\top} = \mbm^{\top}(I - \gamma M)^{-1}$ proves the gradient formula.
The explicit derivatives follow from the definitions of $\phi_i$.
They also give local Lipschitz continuity of $g_i$, because $\bP, \bd$ are $\cC^1$ and $\bK \mapsto [a + bK_i]_{\pm}$ is Lipschitz.~\hfill$\blacksquare$

We are ready to prove Theorem~\ref{thm_kkt_minimizer}.

\textit{Proof [Theorem~\ref{thm_kkt_minimizer}].}

\emph{Step 1 (Existence and necessity).}
By Assumption~\ref{assump_stabilizing_controller}, there exists $\bK^{\mathrm{ref}}\in\sC\cap\sD$.
Since $\sC$ is closed, Lemma~\ref{lem_finite_cost}(c)--(d) implies that $\cJ$ attains its minimum over $\sC$ on the nonempty compact sublevel set $\{\bK\in\sC:\cJ(\bK)\le\cJ(\bK^{\mathrm{ref}})\}$.
Every minimizer belongs to $\sC\cap\sD$.
Since $\sD$ is open, $\cJ$ is $\cC^1$ there, and $\sC$ is convex, first-order necessity gives~\eqref{eq_kkt_conditions}.

\emph{Step 2 (KKT points are optimal).}
Let $\bK\in\sC\cap\sD$ satisfy~\eqref{eq_kkt_conditions}.
By Lemma~\ref{lem_gradient}, $g_i=d_i\Upsilon_{\bK,i}'(K_i)$.
Since $d_i>0$ and $N_{\sC_i}(K_i)$ is a cone, the KKT conditions are equivalent to
\begin{equation}
    0\in\Upsilon_{\bK,i}'(K_i)+N_{\sC_i}(K_i),
    \qquad i\in\{1,2\}.
\end{equation}
Convexity of $\Upsilon_{\bK,i}$ implies that $K_i$ minimizes it over $\sC_i$.
For $x\ne0$ in $\sX_i$, writing $u=\zeta x$ identifies $u\in\sA(x)$ with $\zeta\in\sC_i$.
Thus, \eqref{eq_Q_upsilon} shows that $\mu_{\bK}(x)$ minimizes $Q_{\bK}(x,\cdot)$ over $\sA(x)$.
This also holds at $x=0$ since $Q_{\bK}(0,u)\ge ru^2$ and $Q_{\bK}(0,0)=0$.
Therefore,
\begin{equation}\label{eq_bellman_verification}
    \cJ_{\bK}(x)=\min_{u\in\sA(x)}Q_{\bK}(x,u).
\end{equation}
The $2\beta$-strong convexity of $Q_{\bK}(x,\cdot)$ and constrained first-order optimality give
\begin{equation}\label{eq_action_gap}
    Q_{\bK}(x,u)-\cJ_{\bK}(x)
    \ge\beta|u-\mu_{\bK}(x)|^2,\quad u\in\sA(x).
\end{equation}

Let $\mu$ be any admissible controller.
Its trajectories are feasible and have finite cost almost surely.
Consequently, $\gamma^n x_n^2\to0$, so $\gamma^n\cJ_{\bK}(x_n)\to0$ by~\eqref{eq_cost_closed_form}.
Multiplying~\eqref{eq_action_gap} by $\gamma^t$ and summing over $0\le t<n$ along these trajectories telescopes the value terms.
Retaining only the squared discrepancy at $t=0$, letting $n\to\infty$, and taking expectations yields
\begin{equation}\label{eq_controller_comparison}
    \cJ(\mu)-\cJ(\bK)
    \ge\beta\,\E\big[|\mu(x_0)-\mu_{\bK}(x_0)|^2\big]\ge0.
\end{equation}
Hence $\mu_{\bK}$ is optimal among all admissible controllers.

\emph{Step 3 (Uniqueness).}
If $\bK,\bK'\in\sC\cap\sD$ both satisfy~\eqref{eq_kkt_conditions}, Step~2 gives $\cJ(\bK')=\cJ(\bK)$.
Applying~\eqref{eq_controller_comparison} to $\mu=\mu_{\bK'}$ yields $0\ge\beta\sum_{i=1}^2m_i(K_i'-K_i)^2$.
Since $m_i>0$, $\bK'=\bK$.
Together with Step~1, this establishes uniqueness of both the KKT point and the optimal gain pair.~\hfill$\blacksquare$

The next lemma extends the quadratic growth and gradient dominance bounds of \citet[Lemma~2]{rodriguezgil2026training} to the entire feasible finite-cost domain.
Since the gradient need not vanish at a constrained optimum, we establish gradient dominance in terms of the projected residual $h$.

\begin{lemma}\label{lem_gain_bounds}
    Let Assumptions~\ref{assump_initial_distribution} and~\ref{assump_stabilizing_controller} hold.
    Then, for every $\bK\in\sC\cap\sD$,
    \begin{equation}\label{eq_gain_bounds}
        \beta\sum_{i=1}^2 m_i(K_i-K_i^\star)^2
        \le\Delta(\bK)
        \le\sum_{i=1}^2\frac{d_i^\star h_i(\bK)^2}{4\beta m_i^2}.
    \end{equation}
\end{lemma}

\textit{Proof.}
\emph{Quadratic growth.}
Applying~\eqref{eq_controller_comparison} with reference gain $\bK^\star$ and $\mu=\mu_{\bK}$ yields
\begin{equation}
        \Delta(\bK)
        \ge\beta\,\E\big[|\mu_{\bK}(x_0)-\mu_{\bK^\star}(x_0)|^2\big]
        =\beta\sum_{i=1}^2m_i(K_i-K_i^\star)^2.
\end{equation}

\emph{Projected gradient dominance.}
Let $\bP^\star\triangleq\bP(\bK^\star)$ and $M^\star\triangleq M(\bK^\star)$.
Since $(I-\gamma M^\star)\bP^\star=f(\bK^\star)$, the occupancy identity~\eqref{eq_occupancy} yields
\begin{equation}
    \begin{aligned}
        \Delta(\bK)
        &=\bd(\bK^\star)^\top(I-\gamma M^\star)
        (\bP(\bK)-\bP^\star)\\
        &=\sum_{i=1}^2d_i^\star
        \big[P_i(\bK)-\Upsilon_{\bK,i}(K_i^\star)\big].
    \end{aligned}
\end{equation}
Write $t_i\triangleq K_i^\star-K_i$ and suppress the argument $\bK$ in $g_i$, $h_i$, and $d_i$.
By~\eqref{eq_h_def}, $h_i-g_i\in N_{\sC_i}(K_i)$, so $(h_i-g_i)t_i\le0$.
The $2\beta$-strong convexity of $\Upsilon_{\bK,i}$ and Lemma~\ref{lem_gradient} give
\begin{equation}
        P_i(\bK)-\Upsilon_{\bK,i}(K_i^\star)
        \le-\frac{g_i}{d_i}t_i-\beta t_i^2
        \le-\frac{h_i}{d_i}t_i-\beta t_i^2
        \le\frac{h_i^2}{4\beta d_i^2}.
\end{equation}
The last inequality follows by completing the square.
Summing with weights $d_i^\star$ and using $d_i\ge m_i$ establishes the upper bound in~\eqref{eq_gain_bounds}.~\hfill$\blacksquare$

\section{Parameter-Level Analysis}
\label{section_parameter_level_analysis}

We characterize the projected weight flow in mirror coordinates and use the gain-level bounds of Lemma~\ref{lem_gain_bounds} to establish exponential convergence.

\subsection{Preliminaries}
\label{section_parameter_preliminaries}

We first collect the coordinate and lifting identities used in the analysis of the projected weight flow and Algorithm~\ref{alg_model_free}.
For a fixed partition $(\sF_1, \sF_2)$ of $\sI$, define $\fK_{i, \theta} \triangleq K_i^0 + \sum_{j \in \sF_i} v_j w_j$ and $\fK_{\theta} \triangleq (\fK_{1,\theta}, \fK_{2,\theta})$.
When $\sF_i$ agrees with the sign group $\sI_i$, one has $\fK_{\theta} = \bK_{\theta}$.
For $\nu > 0$, direct differentiation of \eqref{eq_psi_function} gives $\Psi_{\nu}(0) = 0$ and
\begin{equation}\label{eq_psi_derivatives}
    \Psi_{\nu}'(R) {=} \frac{1}{2} \arsinh \Big(\frac{2R}{\nu} \Big), \quad \Psi_{\nu}''(R) {=} \frac{1}{\sqrt{\nu^2 + 4R^2}} {>} 0.
\end{equation}
Hence $\Psi_{\nu}'$ is a strictly increasing bijection with inverse
\begin{equation}\label{eq_psi_inverse}
    (\Psi_{\nu}')^{-1}(y) = ({\nu}/{2}) \sinh(2y).
\end{equation}
Under Assumption~\ref{assump_initial_parameters}, the quantities in \eqref{eq_initial_quantities} satisfy $\nu_i > 0$.
Let $\by_0\triangleq(y_{1,0},y_{2,0})$, with $y_{i,0}$ as in \eqref{eq_mirror_coordinates}.
By \eqref{eq_initial_quantities} and \eqref{eq_mirror_coordinates},
\begin{equation}\label{eq_y0_identities}
    \sinh(2y_{i,0})=\frac{2R_i(0)}{\nu_i},
    \qquad
    \cosh(2y_{i,0})=\frac{\cG_i(0)}{\nu_i}.
\end{equation}
For $j \in \sI_{i,0}$, set $p_{j,0} \triangleq w_{j,0} - v_{j,0}$ and $q_{j,0} \triangleq w_{j,0} + v_{j,0}$, and define the weights $\theta = \Theta(\by)$ by
\begin{equation}\label{eq_Theta}
    \begin{aligned}
        w_j & = \frac{1}{2} \big(p_{j,0} e^{y_{i,0} - y_i} + q_{j,0} e^{y_i - y_{i,0}}\big),\\
        v_j & = \frac{1}{2} \big(q_{j,0} e^{y_i - y_{i,0}} - p_{j,0} e^{y_{i,0} - y_i}\big).
    \end{aligned}
\end{equation}

\begin{lemma}\label{lem_group_flow}
Let Assumption~\ref{assump_initial_parameters} hold and take $\sF_i = \sI_{i,0}$ in $\fK_{\theta}$.
The following statements hold for $i \in \{1,2\}$.
\begin{enumerate}[label=(\alph*),leftmargin=1.7em, itemsep=1pt, parsep=-1pt, topsep=-0pt, partopsep=-1pt]
    \item Each $\widehat{K}_i$ is a $\cC^{\infty}$, strictly increasing bijection of $\R$ with inverse $s \mapsto \Psi_{\nu_i}'(s - K_i^0)$ and derivative $\widehat{K}_i'(y_i) = \nu_i \cosh(2y_i) \ge \nu_i > 0$.
    Thus $\widehat{\bK}$ is a homeomorphism of $\R^2$ and $\widehat{\bK}(\by_0) = \fK_{\theta_0} = \bK_{\theta_0}$.

    \item The map $\Theta$ is $\cC^{\infty}$ with $\Theta(\by_0) = \theta_0$.
    For every $\by \in \R^2$, the weights $\theta = \Theta(\by)$ satisfy $w_j^2 - v_j^2 = \alpha_j^2$ and $\sign w_j = \sign w_{j,0} \ne 0$ for all $j \in \sI$.
    Hence the activation groups equal $\sI_{i,0}$. Evaluating the gains and masses in \eqref{eq_general_residual_masses} at these weights gives
    \begingroup
    \predisplaypenalty=0
    \begin{align}
            R_i = \frac{\nu_i}{2} \sinh(2y_i), \qquad \cG_i = \nu_i \cosh(2y_i),
            \\
            \cG_i^2 - 4R_i^2 = \nu_i^2, \qquad \cG_i = \sqrt{\nu_i^2 + 4R_i^2}.
    \end{align}
    \endgroup
    As a result, $\bK_{\Theta(\by)} = \fK_{\Theta(\by)} = \widehat{\bK}(\by)$ and $\widehat{K}_i'(y_i) = \cG_i$.

    \item Let $h_i:[0,T) \to \R$ be measurable and locally integrable, and set $y_i(\tau) \triangleq y_{i,0} - \int_0^\tau h_i(s)\, ds$.
    Then $\theta(\tau) = \Theta(\by(\tau))$ is the unique locally absolutely continuous solution, with $\theta(0) = \theta_0$, of
    \begin{equation}\label{eq_group_flow}
        \dot{w}_j = -v_j h_i, \qquad \dot{v}_j = -w_j h_i, \qquad j \in \sI_{i,0}.
    \end{equation}
    Along this solution, $\frac{d}{d\tau} \fK_{i, \theta(\tau)} = -\cG_i h_i$ and $\|\dot{\theta}\|^2 = \sum_{i=1}^2 \cG_i h_i^2$. All differential identities hold a.e.

    \item For $\by, \by^{+} \in \R^2$, let $\theta = \Theta(\by)$, $\theta^{+} = \Theta(\by^{+})$, and $\delta_i = y_i^{+} - y_i$.
    For $j \in \sI_{i,0}$, \eqref{eq_mf_lift} holds with $\theta_k = \theta$, $\theta_{k+1} = \theta^{+}$, and $\delta_{i, k} = \delta_i$.
\end{enumerate}
\end{lemma}

\textit{Proof:}
\emph{(a)} The assertions follow from \eqref{eq_psi_inverse}, differentiation of $\widehat{K}_i$, and \eqref{eq_y0_identities}.

\emph{(b)} Smoothness of $\Theta$ and $\Theta(\by_0) = \theta_0$ follow from \eqref{eq_Theta}.
For $j \in \sI_{i,0}$, write $p_j = w_j - v_j$ and $q_j = w_j + v_j$.
At $\theta = \Theta(\by)$, \eqref{eq_Theta} gives $p_j = p_{j,0} e^{y_{i,0} - y_i}$ and $q_j = q_{j,0} e^{y_i - y_{i,0}}$.
Thus $w_j^2 - v_j^2 = p_j q_j = p_{j,0} q_{j,0} = \alpha_j^2 > 0$.
Continuity on the connected domain $\R^2$ implies that $w_j$ retains its initial sign, so the activation groups remain fixed.
Moreover, $\sum_{j \in \sI_{i,0}}(w_{j,0} \pm v_{j,0})^2 = \nu_i e^{\pm 2y_{i,0}}$ by \eqref{eq_y0_identities}, hence
\begin{equation}
    \cG_i \pm 2R_i = \smashoperator{\sum_{j \in \sI_{i,0}}} (w_j \pm v_j)^2 = \nu_i e^{\pm 2y_i}.
\end{equation}
Adding, subtracting, and multiplying these identities gives the formulas for $R_i$, $\cG_i$, and $\cG_i^2 - 4 R_i^2$.
The remaining claims follow from the definitions and part (a).

\emph{(c)} On every compact time interval, $\by$ is absolutely continuous and $\Theta$ is smooth, so $\theta = \Theta(\by)$ is absolutely continuous.
Differentiating \eqref{eq_Theta} gives $\partial_{y_i} w_j = v_j$ and $\partial_{y_i} v_j = w_j$ for $j \in \sI_{i,0}$.
Since $\dot{y}_i = -h_i$, the lift solves \eqref{eq_group_flow} with initial condition $\theta_0$.
Conversely, any locally absolutely continuous solution satisfies $\dot{p}_j = h_i p_j$ and $\dot{q}_j = -h_i q_j$ almost everywhere.
Integration gives $p_j = p_{j,0} \exp({\int_0^\tau h_i(s)\,ds})$ and $q_j=q_{j,0}\exp({-\int_0^\tau h_i(s)\,ds})$, recovering \eqref{eq_Theta} and proving uniqueness.
Part (b) and the chain rule give the gain derivative, while summing $\dot{w}_j^2 + \dot{v}_j^2 = (w_j^2 + v_j^2) h_i^2$ gives the norm identity.

\emph{(d)} The exponential formulas give $p_j^{+} = e^{-\delta_i}p_j$ and $q_j^{+} = e^{\delta_i} q_j$.
Substituting into $w_j^{+} = (p_j^{+} + q_j^{+})/2$ and $v_j^{+} = (q_j^{+} - p_j^{+})/2$ gives \eqref{eq_mf_lift} with the stated substitutions.~\hfill$\blacksquare$

Under Assumptions~\ref{assump_initial_distribution} and~\ref{assump_initial_parameters}, let $\theta$ be feasible for~\eqref{eq_control_problem_theta} with $\sign w_j=\sign w_{j,0}\ne0$ for all $j$.
Each $n_i\triangleq\nabla_\theta K_{i,\theta}$ has $(w_j,v_j)$-components $(v_j,w_j)$ for $j\in\sI_{i,0}$ and vanishes elsewhere.
Thus, $ n_1$ and $ n_2$ are nonzero and orthogonal, so the gains form part of a local coordinate system.
Since $\sD$ is open, the feasible tangent cone is defined by $n_1^\top z\le0$ when $K_{1,\theta}=\bar\kappa_1$ and $n_2^\top z\ge0$ when $K_{2,\theta}=\bar\kappa_2$.
By orthogonality, Euclidean projection of $-\nabla_\theta\cJ(\bK_\theta)=-\sum_i g_i(\bK_\theta)n_i$ onto this cone clips each $-g_i$ to $-h_i$ as in~\eqref{eq_h_def}, yielding~\eqref{eq_projected_weight_flow}.

\subsection{Projected Flow and Exponential Convergence}
\label{section_projected_dynamics}

We prove Theorem~\ref{thm_gain_dynamics} by constructing the projected flow in mirror coordinates and lifting it to the ReLU weights through Lemma~\ref{lem_group_flow}.
The construction also covers $\sC=\R^2$, where $h=g$ and the projection is the identity.

Under Assumptions~\ref{assump_initial_distribution} and~\ref{assump_initial_parameters}, let $\sD_y\triangleq\widehat{\bK}^{-1}(\sD)$, $\sY_i\triangleq\widehat K_i^{-1}(\sC_i)$, and $\sY\triangleq\sY_1\times\sY_2$.
In the constrained case, $\sY_1=(-\infty,\bar y_1]$ and $\sY_2=[\bar y_2,\infty)$, with $\bar y_i$ from \eqref{eq_mirror_coordinates}.
For $\sC=\R^2$, $\sY_1=\sY_2=\R$.
Thus $\sY$ is closed and convex, and Lemmas~\ref{lem_finite_cost}(b) and~\ref{lem_group_flow}(a) give openness of $\sD_y$.
By construction,
\begin{equation}\label{eq_mirror_feasibility}
    \widehat{\bK}(\by)\in\sC
    \quad\iff\quad
    \by\in\sY.
\end{equation}
The projected mirror flow is
\begin{equation}\label{eq_projected_mirror_flow}
    \dot y_i=\Pi_{T_{\sY_i}(y_i)}
    \big[-g_i(\widehat{\bK}(\by))\big],
    \qquad i\in\{1,2\},
\end{equation}
where $\Pi_T$ denotes Euclidean projection onto the tangent cone $T$.
Here $T_{\sY_i}(y_i)=\R$ in the interior; in the constrained case, $T_{\sY_1}(\bar y_1)=(-\infty,0]$ and $T_{\sY_2}(\bar y_2)=[0,\infty)$.
A solution is a locally absolutely continuous curve in $\sY\cap\sD_y$ satisfying \eqref{eq_projected_mirror_flow} almost everywhere.
Along such a solution, the definition of $h_i$ gives $\dot y_i=-h_i(\widehat{\bK}(\by))$ almost everywhere.
If $\bK_{\theta_0}\in\sC\cap\sD$, Lemma~\ref{lem_group_flow}(a) and \eqref{eq_mirror_feasibility} give
\begin{equation}\label{eq_y0_feasible}
    \by_0\in\sY\cap\sD_y,
    \qquad
    \widehat{\bK}(\by_0)=\bK_{\theta_0}.
\end{equation}
The next lemma establishes global existence and uniqueness of solutions to~\eqref{eq_projected_mirror_flow} for any initial point in $\sY\cap\sD_y$.
The projected weight flow uses the initialization in~\eqref{eq_y0_feasible}.

\begin{lemma}\label{lem_projected_global}
    Let Assumptions~\ref{assump_initial_distribution} and~\ref{assump_initial_parameters} hold.
    For every $\by_0\in\sY\cap\sD_y$, \eqref{eq_projected_mirror_flow} has a unique global locally absolutely continuous solution $\by:[0,\infty)\to\sY\cap\sD_y$ with $\by(0)=\by_0$.
    Let $\bK(\tau)\triangleq\widehat{\bK}(\by(\tau))$ and $\cG_i(\tau)\triangleq\widehat{K}_i'(y_i(\tau))$.
    Then, $\bK(\tau)$ remains in a compact subset of $\sC\cap\sD$, and $\tau\mapsto\cJ(\bK(\tau))$ is locally absolutely continuous with
    \begin{equation}\label{eq_projected_decrease}
        \frac{d}{d\tau}\cJ(\bK(\tau))
        =-\sum_{i=1}^2\cG_i(\tau)\dot{y}_i(\tau)^2
        \le0
    \end{equation}
    almost everywhere.
\end{lemma}

\textit{Proof.}
The vector field $-g\circ\widehat{\bK}$ is locally Lipschitz on $\sD_y$ by Lemmas~\ref{lem_gradient} and~\ref{lem_group_flow}(a).
Around any point of $\sY\cap\sD_y$, multiply this field by a smooth cutoff compactly supported in $\sD_y$ and equal to one nearby, and extend it by zero to $\R^2$.
The resulting field is Lipschitz.
Since $\sY$ is closed and convex, hence prox-regular, \citet[Theorem~6.13]{hauswirth2021projected} give local existence and uniqueness under the Euclidean metric.
Let $\by:[0,\tau_{\max})\to\sY\cap\sD_y$ be the corresponding maximal solution.

By~\eqref{eq_mirror_feasibility}, $\bK(\tau)\in\sC\cap\sD$ throughout its interval of existence.
Since $\cJ\circ\widehat{\bK}$ is $\cC^1$ on $\sD_y$, the cost is locally absolutely continuous.
The coordinate-wise projection in~\eqref{eq_projected_mirror_flow} gives $\dot y_i\in\{-g_i(\bK),0\}$ almost everywhere.
Thus, $g_i(\bK)\dot y_i=-\dot y_i^2$, and the chain rule yields~\eqref{eq_projected_decrease}.

By Lemma~\ref{lem_finite_cost}(d) and closedness of $\sC$, the sublevel set
\begin{equation}
    S\triangleq\{\bK\in\sC:
    \cJ(\bK)\le\cJ(\widehat{\bK}(\by_0))\}
\end{equation}
is a compact subset of $\sC\cap\sD$ containing the gain trajectory.
By Lemma~\ref{lem_group_flow}(a), $\widehat{\bK}^{-1}(S)$ is a compact subset of $\sY\cap\sD_y$ containing the mirror trajectory.
Since $|\dot y_i|\le|g_i(\bK)|$ almost everywhere and $g$ is continuous on $S$, the velocity is bounded.
If $\tau_{\max}<\infty$, the solution would therefore have a limit in $\widehat{\bK}^{-1}(S)$ and could be extended by local existence, contradicting maximality.
Hence $\tau_{\max}=\infty$.~\hfill$\blacksquare$

\textit{Proof [Theorem~\ref{thm_gain_dynamics}]:}
Take $\sF_i=\sI_{i,0}$ in $\fK_\theta$.
All differential identities below hold almost everywhere in $\tau$.

\emph{Existence, uniqueness, and (a).}
The functions $h_i$ are Borel on $\sC\cap\sD$ and satisfy $|h_i|\le|g_i|$.
By~\eqref{eq_y0_feasible} and Lemma~\ref{lem_projected_global}, \eqref{eq_projected_mirror_flow} has a unique global solution $\by$ from $\by_0$.
Set $\bK {=} \widehat{\bK}(\by)$, so $\dot{y}_i {=} -h_i(\bK)$.
Lemma~\ref{lem_group_flow}(b)--(c) shows that $\theta=\Theta(\by)$ is locally absolutely continuous, starts at $\theta_0$, and solves \eqref{eq_projected_weight_flow}.
It also gives the neuron invariants and fixed activation groups, with $\bK_\theta=\fK_\theta=\bK\in\sC\cap\sD$, proving~(a).

Conversely, let $\widetilde\theta$ be another solution with the same initial condition.
The functions $\widetilde h_i(\tau)\triangleq h_i(\fK_{\widetilde\theta(\tau)})$ are measurable and locally bounded, since $h_i$ is Borel, $|h_i|\le|g_i|$, and the frozen gains form a continuous curve in $\sC\cap\sD$.
Lemma~\ref{lem_group_flow}(c) gives $\widetilde\theta=\Theta(\widetilde{\by})$, where $\widetilde y_i(\tau)=y_{i,0}-\int_0^\tau\widetilde h_i(s)\,ds$.
Part (b) of that lemma gives $\fK_{\widetilde\theta}=\widehat{\bK}(\widetilde{\by})$, so \eqref{eq_mirror_feasibility} and the definition of $h_i$ show that $\widetilde{\by}$ solves \eqref{eq_projected_mirror_flow} from $\by_0$.
Dual uniqueness therefore gives $\widetilde{\by}=\by$ and $\widetilde\theta=\theta$ on their common interval.

\emph{(b).}
Lemma~\ref{lem_group_flow}(b)--(c) gives $\cG_i^2-4R_i^2=\nu_i^2$, $\cG_i=\sqrt{\nu_i^2+4R_i^2}$, and $\dot R_i=\dot K_i=-\cG_i h_i(\bK)$, proving \eqref{eq_gain_flow}.
Differentiating $\cG_i=\nu_i\cosh(2y_i)$ yields $\dot{\cG}_i=2\nu_i\sinh(2y_i)\dot y_i=-4R_i h_i(\bK)$.

\emph{(c).}
Let $\bR=\bK-\bK^0$, $F(\bR)=\cJ(\bK^0+\bR)$, and $\Psi(\bR)=\sum_{i=1}^2\Psi_{\nu_i}(R_i)$.
The residual curve is locally absolutely continuous in $(\sC-\bK^0)\cap(\sD-\bK^0)$.
On the open set $\sD-\bK^0$, $F$ is $\cC^1$ and $\Psi$ is $\cC^2$ with positive definite Hessian.
Equation~\eqref{eq_psi_derivatives} and Lemma~\ref{lem_group_flow}(b) give $\nabla\Psi(\bR)=\by$ and $\nabla^2\Psi(\bR)=\diag(1/\cG_1,1/\cG_2)$ along the curve.
The clipping rule gives $h_i(\bK)-g_i(\bK)\in N_{\sC_i}(K_i)$; this difference is zero when $\sC=\R^2$.
Since $\nabla F(\bR)=g(\bK)$ and $\dot y_i=-h_i(\bK)$, translation of the normal cone yields
\begin{equation}
    \frac{d}{d\tau}\nabla\Psi(\bR)
    +\nabla F(\bR)
    +N_{\sC-\bK^0}(\bR)\ni0.
\end{equation}
Thus $\bR$ is the claimed projected mirror flow.

\emph{(d).}
Local absolute continuity of the cost follows from Lemma~\ref{lem_projected_global}.
The dissipation identities follow from~\eqref{eq_projected_decrease}, $\dot y_i=-h_i(\bK)$, and Lemma~\ref{lem_group_flow}(c).~\hfill$\blacksquare$

Equivalently, the gains follow the autonomous projected flow $\dot{\bK}=-\diag(\cG_1,\cG_2)\,h(\bK)$, where $h=(h_1, h_2)$ and $\cG_i=\sqrt{\nu_i^2+4(K_i-K_i^0)^2}\ge\nu_i>0$.
For a fixed baseline, the initialization determines $\nu_i$ and $\bK_{\theta_0}$.
The preconditioner satisfies $\cG_i\approx\nu_i$ when $|K_i-K_i^0|\ll\nu_i$ and $\cG_i\approx2|K_i-K_i^0|$ when $|K_i-K_i^0|\gg\nu_i$.

For $\sC=\R^2$, the chain rule shows that~\eqref{eq_relu_gradient_flow} and~\eqref{eq_projected_weight_flow} with $h=g$ coincide as long as the input weights retain their initial signs.
By Theorem~\ref{thm_gain_dynamics}, any solution of~\eqref{eq_relu_gradient_flow} therefore agrees with the unique global solution of~\eqref{eq_projected_weight_flow} until some $w_j$ first vanishes.
Since $w_j^2(\tau)\ge\alpha_j^2>0$ along the latter solution, continuity rules out such a first zero, proving Corollary~\ref{cor_unconstrained_gain_dynamics}.

We now prove exponential convergence using cost dissipation, Lemma~\ref{lem_gain_bounds}, and the weight lift.

\textit{Proof [Theorem~\ref{thm_weight_realization}].}
Along the flow, write $\bK=\bK(\tau)$ and $h_i=h_i(\bK)$.
Since $\lambda d_i^\star\le4\beta\nu_i m_i^2$ and $\cG_i\ge\nu_i$, Theorem~\ref{thm_gain_dynamics}(d) and Lemma~\ref{lem_gain_bounds} yield, almost everywhere,
\begin{equation}
    \dot\Delta_\tau
    =-\sum_{i=1}^2\cG_i h_i^2
    \le-\sum_{i=1}^2\nu_i h_i^2
    \le-\lambda\Delta_\tau.
\end{equation}
Local absolute continuity and Gr\"onwall's inequality give $\Delta_\tau\le\Delta_0e^{-\lambda\tau}$.
The gain bound follows from~\eqref{eq_gain_bounds}.

For the weights, define $\cL\triangleq\Theta\circ\widehat{\bK}^{-1}$ and $\theta^\star\triangleq\cL(\bK^\star)$.
By Lemma~\ref{lem_group_flow}(b)--(c), $\theta(\tau)=\cL(\bK(\tau))$ and $\bK_{\theta^\star}=\bK^\star$.
The block $\cL_i$ corresponding to $\sI_{i,0}$ depends only on $K_i$.
Differentiating~\eqref{eq_Theta} gives $\partial_{y_i}(w_j,v_j)=(v_j,w_j)$ for $j\in\sI_{i,0}$.
Since $\widehat K_i'(y_i)=\cG_i$, we obtain
\begin{equation}
    \|\cL_i'(K_i)\|^2
    =\frac{\sum_{j\in\sI_{i,0}}(v_j^2+w_j^2)}{\cG_i^2}
    =\frac{1}{\cG_i}
    \le\frac{1}{\nu_i}.
\end{equation}
Integrating each block between $K_i^\star$ and $K_i(\tau)$, summing the squared bounds, and applying~\eqref{eq_gain_bounds} yields
\begin{equation}
    \|\theta(\tau)-\theta^\star\|^2
    \le\sum_{i=1}^2\frac{(K_i(\tau)-K_i^\star)^2}{\nu_i}
    \le\frac{\Delta_\tau}{\beta\min_i(m_i\nu_i)}.
\end{equation}
Thus both convergence rates are at least $\lambda/2$.
Since $\bK_{\theta^\star}=\bK^\star$, Theorem~\ref{thm_kkt_minimizer} establishes both optimality claims.~\hfill$\blacksquare$

\section{Model-Free Policy Gradient}
\label{section_model_free}

We prove Theorem~\ref{thm_model_free} by combining the weight lift of Lemma~\ref{lem_group_flow} with the Bellman acceptance test and positive-probability descent events.
Throughout this section, consider \eqref{eq_control_problem_theta} with discounted cost $(0<\gamma<1)$, and write $\bK_k \triangleq \widehat{\bK}(\by_k)$ and $\widetilde{\bK}_k \triangleq \widehat{\bK}(\widetilde{\by}_k)$.
For $\bK \in \sC$, abbreviate $\cT_{\bK}(\bP) \triangleq \cT(\widetilde f(\bK),\widetilde M(\bK),\bP)=f(\bK)+\gamma M(\bK)\bP$, using the exact measurements in \eqref{eq_mf_measurements}.

\begin{lemma}\label{lem_mf_lift}
Let Assumption~\ref{assump_initial_parameters} hold and $\bK_{\theta_0}\in\sC$.
For any finite proposal vectors $\widehat{g}_k$ and step sizes $\eta_k>0$, form the clipped candidates in \eqref{eq_mf_dual_step}, retain either the candidate or the current dual coordinates, and apply \eqref{eq_mf_lift} using their actual increment.
Then, for every $k$, with $\by_k=(y_{1,k},y_{2,k})$,
\begin{equation}\label{eq_mf_lift_identities}
    \begin{gathered}
        \theta_k=\Theta(\by_k),\qquad \bK_{\theta_k}=\widehat{\bK}(\by_k)\in\sC,\\
        w_{j,k}^2-v_{j,k}^2=\alpha_j^2,\qquad \sign w_{j,k}=\sign w_{j,0}.
    \end{gathered}
\end{equation}
Every action used to construct the estimator \eqref{eq_mf_gradient_sample} or to validate a feasible candidate satisfies the constraints.
\end{lemma}

\textit{Proof:}
Lemma~\ref{lem_group_flow}(d) and induction give $\theta_k=\Theta(\by_k)$, including rejected steps whose increments are zero.
Part (b) of that lemma gives the gain identity and neuron invariants.
Clipping and retention preserve $\by_k\in\sY$, so \eqref{eq_mirror_feasibility} gives gain feasibility.
The exploratory gain is $K_1-\sigma Z\in\sC_1$ for nonnegative states and $K_2+\sigma Z\in\sC_2$ for negative states.
All other actions use a feasible current or candidate gain, so \eqref{eq_constraint_states} proves action feasibility.~\hfill$\blacksquare$

\begin{lemma}\label{lem_mf_certificate}
Let Assumption~\ref{assump_initial_distribution} hold, $\bK \in \sC \cap \sD$, and $\widetilde{\bK} \in \sC$ satisfy $\cT_{\widetilde{\bK}} \big(\bP(\bK)\big) \le \bP(\bK)$ component-wise.
Then $\widetilde{\bK}\in\sD$, $\bP(\widetilde{\bK})\le\bP(\bK)$ component-wise, and
\begin{equation}\label{eq_mf_certificate_decrease}
    \cJ(\bK)-\cJ(\widetilde{\bK})
    =\sum_{i=1}^2 d_i(\widetilde{\bK})
    \big[P_i(\bK)-\Upsilon_{\bK,i}(\widetilde K_i)\big]\ge0.
\end{equation}
\end{lemma}

\textit{Proof:}
Write $\bP=\bP(\bK)>0$ and $A=\gamma M(\widetilde{\bK})\ge0$.
Since $f_i(\widetilde{\bK})\ge q$, acceptance gives $A\bP\le\bP-q\mathbf1\le(1-q/\max_iP_i)\bP$.
The weighted maximum norm with weights $P_i$ therefore gives $\rho(A)\le1-q/\max_iP_i<1$, so Lemma~\ref{lem_finite_cost}(b) first establishes $\widetilde{\bK}\in\sD$.
Consequently, $(I-A)^{-1}=\sum_{t\ge0}A^t\ge0$ and
\begin{equation}
    \bP-\bP(\widetilde{\bK})
    =(I-A)^{-1}\big[\bP-f(\widetilde{\bK})-A\bP\big]\ge0.
\end{equation}
Multiplying by $\mbm^{\top}$ and using \eqref{eq_Q_upsilon} and \eqref{eq_occupancy} proves \eqref{eq_mf_certificate_decrease}.~\hfill$\blacksquare$

Under the hypotheses of Theorem~\ref{thm_model_free}, the preceding lemmas ensure that all retained gains belong to
\begin{equation}\label{eq_mf_invariant_sublevel}
    \sB\triangleq\{\bK\in\sC:\cJ(\bK)\le\cJ(\bK_{\theta_0})\},
\end{equation}
which is compact and contained in $\sD$ by Lemma~\ref{lem_finite_cost}(d).
By Assumption~\ref{assump_initial_distribution}, independent resets yield both signs in finitely many trials almost surely.
For each sign $i$, \eqref{eq_mf_measurements} recovers $f_i(\bK)$ and row $i$ of $M(\bK)$ exactly.
Thus the initial value vector and every acceptance test are computable from feasible one-step transitions, and Lemma~\ref{lem_mf_certificate} justifies the inverse used after acceptance.
Every realization of the estimator \eqref{eq_mf_gradient_sample} uses finitely many transitions almost surely and has finite output, even when the reset distribution is unbounded.
Induction and a countable intersection therefore make the entire iteration well-defined almost surely.

\begin{lemma}\label{lem_mf_progress}
Under the hypotheses of Theorem~\ref{thm_model_free}, let $\cF_k$ be the $\sigma$-algebra generated by all samples and resets preceding iteration $k$, and set $\Delta_k\triangleq\Delta(\bK_k)$ and $s_k\triangleq\eta_k/\sigma_k$.
For every $\varepsilon>0$, there are constants $c_{\varepsilon}>0$ and $k_{\varepsilon}<\infty$ such that, for $k\ge k_{\varepsilon}$,
\begin{equation}\label{eq_mf_expected_decrease}
    \E[\Delta_k-\Delta_{k+1}\mid\cF_k]
    \ge c_{\varepsilon}s_k\ind{\{\Delta_k\ge\varepsilon\}}.
\end{equation}
\end{lemma}

\textit{Proof:}
For $\bK=\widehat{\bK}(\by)\in\sB$, define the Bellman derivatives and projected residuals by
\begin{equation}
    e_i(\bK)\triangleq\Upsilon_{\bK,i}'(K_i),\qquad
    \cR_i(\by)\triangleq y_i-\Proj_{\sY_i}\big(y_i-e_i(\bK)\big).
\end{equation}
These residuals are continuous and vanish simultaneously exactly at the KKT gain, because $g_i=d_ie_i$ with $d_i>0$ and $\widehat K_i$ is strictly increasing.
Theorem~\ref{thm_kkt_minimizer} therefore implies that, on the compact set $\sB_{\varepsilon}\triangleq\{\bK\in\sB:\Delta(\bK)\ge\varepsilon\}$, there exists $a_{\varepsilon}>0$ such that $\max_i|\cR_i(\by)|\ge a_{\varepsilon}$.
If this set is empty, the result is immediate.
Otherwise, on $\{\Delta_k\ge\varepsilon\}$ choose a maximizing coordinate $i$, breaking ties by the smaller index.
The explicit projection onto a half-line shows that $|e_i(\bK)|\ge a_{\varepsilon}$ and that a dual displacement of length at most $a_{\varepsilon}$ in direction $-\sign e_i(\bK)$ is feasible.

Choose $0<L<U<\infty$ such that $p_i\triangleq\Prob\{x_0\in\sX_i,\ L\le|x_0|\le U\}>0$ for both $i$; such an interval exists because $m_1,m_2>0$.
Consider the event on which all $N_k$ samples have $\ft=0$, their reset states in this interval and sign $i$, and the same $Z\in\{0,1\}$ chosen to make the $i$-th estimator component have the sign of $e_i(\bK_k)$.
This choice is possible since $\chi(0)>0$ and $\chi(1)<0$, with the estimator reversing signs in region $2$.
Conditional independence gives this event probability at least
\begin{equation}
    p_0\triangleq\left[{(1-\gamma)}/{3} \min_i p_i\right]^{N_{\max}}>0.
\end{equation}
On this event only coordinate $i$ is updated, and every sample has
\begin{equation}\label{eq_mf_rollout_bounds}
    \begin{aligned}
        qL^2 \le \hat Q & \le Q_{\bK_k}(x_0, u_0) = x_0^2\Upsilon_{\bK_k,i}\big(\! K_{i,k} {+} (-1)^i\sigma_kZ \!\big) {\le} C_Q.
    \end{aligned}
\end{equation}
The lower bound uses $H_k\ge1$ and the positive initial state cost; the middle inequality uses nonnegative omitted costs after the single exploratory action.
The constant $C_Q<\infty$ is uniform in $k$ and $H_k$, since $\bK_k\in\sB$, $|x_0|\le U$, $\sigma_k\le\bar\sigma$, and $\bP$ is continuous on $\sB$.
Thus, with $A_0=3qL^2/[2(1-\gamma)]>0$ and $B_0=6C_Q/(1-\gamma)$, averaging same-sign samples gives
\begin{equation}
    A_0s_k \le \eta_k |\widehat{g}_{i,k}| \le B_0s_k, \qquad \sign \widehat{g}_{i,k} = \sign e_i(\bK_k).
\end{equation}
Since $s_k\to0$, these favorable dual steps are eventually shorter than $\min\{a_{\varepsilon},1\}$, so clipping does not alter them.
The derivative $\widehat K_i'\ge\nu_i>0$ is uniformly bounded above on the unit neighborhood of the compact set $\widehat{\bK}^{-1}(\sB)$.
Consequently, constants $A_1,B_1>0$ independent of $k$ give, for $\Delta K_{i,k}=\widetilde K_{i,k}-K_{i,k}$,
\begin{equation}
    A_1s_k\le|\Delta K_{i,k}|\le B_1s_k,
    \qquad \sign \Delta K_{i,k}=-\sign e_i(\bK_k).
\end{equation}
The derivatives $\Upsilon_{\bK,i}'$ have a common Lipschitz constant $L_{\Upsilon}$ for $\bK\in\sB$: their two quadratic pieces have second derivatives bounded by $2r+2\gamma b^2\max_{\bK\in\sB,j}P_j(\bK)$.
For all sufficiently large $k$, the resulting Taylor bound yields
\begin{equation}
    \begin{aligned}
        P_i(\bK_k)-\Upsilon_{\bK_k,i}(\widetilde K_{i,k})
        &\ge |e_i(\bK_k)|\,|\Delta K_{i,k}|-\tfrac12L_{\Upsilon}|\Delta K_{i,k}|^2\\
        &\ge\tfrac12a_{\varepsilon}A_1s_k.
    \end{aligned}
\end{equation}
The other row is unchanged, so this proposal satisfies the acceptance inequality.
Lemma~\ref{lem_mf_certificate} and $d_i(\widetilde{\bK}_k)\ge m_i$ give a cost decrease at least $\tfrac12(\min_i m_i)a_{\varepsilon}A_1s_k$ on the favorable event.
All other proposals produce a nonnegative decrease, including rejected steps.
Multiplication by the lower probability bound $p_0$ proves \eqref{eq_mf_expected_decrease}.~\hfill$\blacksquare$

\textit{Proof [Theorem~\ref{thm_model_free}]:}
Lemmas~\ref{lem_mf_lift}--\ref{lem_mf_certificate} and the preceding reset argument establish almost-sure well-definedness.

\emph{(a)} Lemma~\ref{lem_mf_lift} ensures feasibility of every applied action, including exploration and validation.

\emph{(b)} Exact policy evaluation and Lemmas~\ref{lem_mf_lift}--\ref{lem_mf_certificate} give, by induction, $\bK_k \in \sC \cap \sD$, $\bP_k = \bP(\bK_k)$, and $\bP_{k+1} \le \bP_k$ component-wise, with equality upon rejection.
Hence $\cJ(\bK_{k+1}) \le \cJ(\bK_k)$.

\emph{(c)} The neuron invariants and signs are preserved by~\eqref{eq_mf_lift_identities}.

\emph{(d)} By (b), $0\le\Delta_k\le\Delta_0$ is nonincreasing, so it has an almost-sure limit $\Delta_\infty$ and integrable decreases.
Taking expectations in \eqref{eq_mf_expected_decrease} and telescoping gives, for every $\varepsilon>0$,
\begin{equation}
    c_{\varepsilon}\sum_{k\ge k_{\varepsilon}} s_k\Prob\{\Delta_k\ge\varepsilon\}\le\Delta_0<\infty.
\end{equation}
If $\Prob\{\Delta_\infty\ge\varepsilon\}>0$, monotonicity would bound all probabilities in this sum below by the same positive number, contradicting $\sum_k s_k=\infty$.
Taking $\varepsilon=1/n$ for every $n\in\N_{\ge1}$ and applying countable subadditivity yields $\Delta_\infty=0$ almost surely.
Quadratic growth in Lemma~\ref{lem_gain_bounds} therefore implies $\bK_k\to\bK^\star$ almost surely.
By~\eqref{eq_mf_lift_identities}, $\theta_k=\cL(\bK_k)$ with the same lifting map $\cL$ as in the proof of Theorem~\ref{thm_weight_realization} for the same initialization.
Continuity of $\cL$ therefore gives $\theta_k\to\cL(\bK^\star)=\theta^\star$ almost surely.~\hfill$\blacksquare$

\section{Numerical Analysis}
\label{section_numerics}

Throughout the simulations, we use $a=0.9$, $b=0.1$, $q=2$, $r=0.01$, $\gamma=0.98$, and $x_0\sim\Unif(-3.5,3.5)$.
The constraint coefficients $c_{x,1}=7$, $c_{x,2}=5.5$, and $c_{u,1}=c_{u,2}=1$ yield $\sC=(-\infty,-7]\times[-5.5,\infty)$.

First, we compare the ReLU and direct parametrizations with and without constraints.
The ReLU gains follow~\eqref{eq_gain_flow}, whereas the direct gains satisfy $\dot{K}_i = -h_i(\bK)$, with $h=g$ in both unconstrained cases.
Both parametrizations start from the same baseline $\bK^{0}$.
Specifically, the ReLU network has $10$ neurons with input weights $w_{j,0}=-w_{j+5,0}=j/\sqrt{55}$ for $j=1,\ldots,5$ and zero output weights ($\bv(0) = \mathbf{0}$), yielding $\nu_1 = \nu_2 = 1$.
\begin{figure}[htbp]
    \centering
    \includegraphics[width=0.95\linewidth]{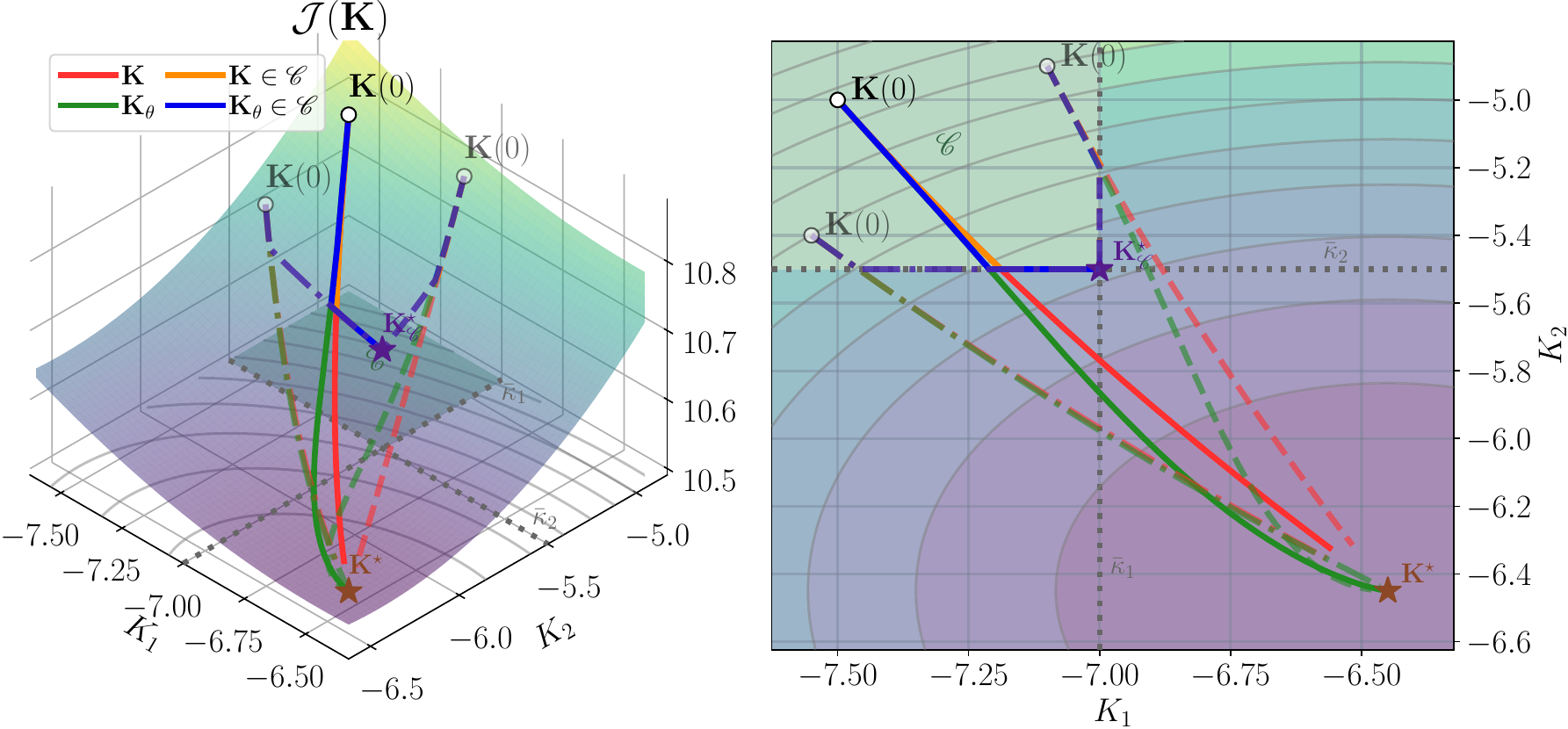}
    \caption{Flows on the cost surface (left) and in gain space (right).}
    \label{fig_cost_surface}
\end{figure}
Figure~\ref{fig_cost_surface} shows the flow solutions computed using \texttt{ode45} over $\tau\in[0,15]$ for $\bK^{0} \in \{(-7.5, -5.0), (-7.1, -4.9), \allowbreak (-7.55, -5.4) \}$.
The coordinate-wise scaling in~\eqref{eq_gain_flow} yields different paths for the ReLU and direct parametrizations, most evident in the unconstrained case.
For each parametrization, the constrained and unconstrained trajectories coincide until reaching the boundary of $\sC$, since $h = g$ in its interior.

\begin{figure}[htbp]
    \centering
    \includegraphics[width=\linewidth]{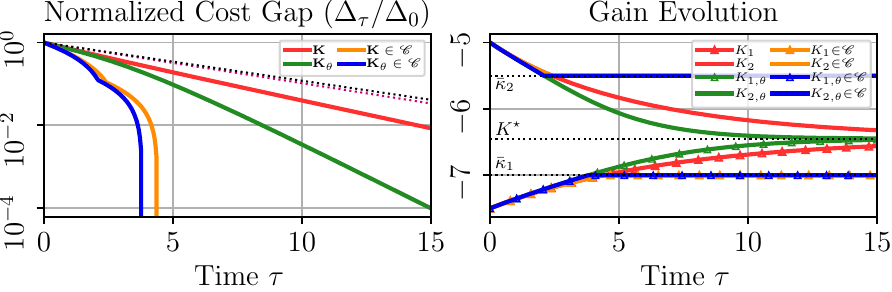}
    \caption{Normalized cost gap (left) and gains (right).
    The cost gaps use $\cJ_{\sC}^\star$ for constrained flows and $\cJ^\star$ otherwise.
    Dotted lines show the theoretical upper bounds for the constrained (black) and unconstrained (magenta) ReLU flows.}
    \label{fig_unconstrained}
\end{figure}
For $\bK^{0} = (-7.5, -5.0)$, Figure~\ref{fig_unconstrained} shows that the ReLU parametrization reduces the normalized cost gap faster than the direct one in both constrained and unconstrained cases.
Theorem~\ref{thm_weight_realization} and Corollary~\ref{cor_unconstrained_convergence} yield the upper bound $\Delta_\tau/\Delta_0\le e^{-\lambda\tau}$ for the ReLU flows, with $\lambda\approx0.2127$ and $\lambda\approx0.2263$, respectively.
Both theoretical bounds are conservative in this experiment.

Second, for the ReLU parametrization, we compare Algorithm~\ref{alg_model_free} with a variant that omits the Bellman test (BT).
We use $N_k=2048$ with BT and $N_k\in\{2048,4096,8192\}$ without BT.
For each configuration, we perform $20$ independent runs of $10{,}000$ iterations with $\eta_k=2/(k+100)$, $\sigma_k=4(1+k/100)^{-1/8}$, and $H_k=10$.
\begin{figure}[htbp]
    \centering
    \includegraphics[width=0.95\linewidth]{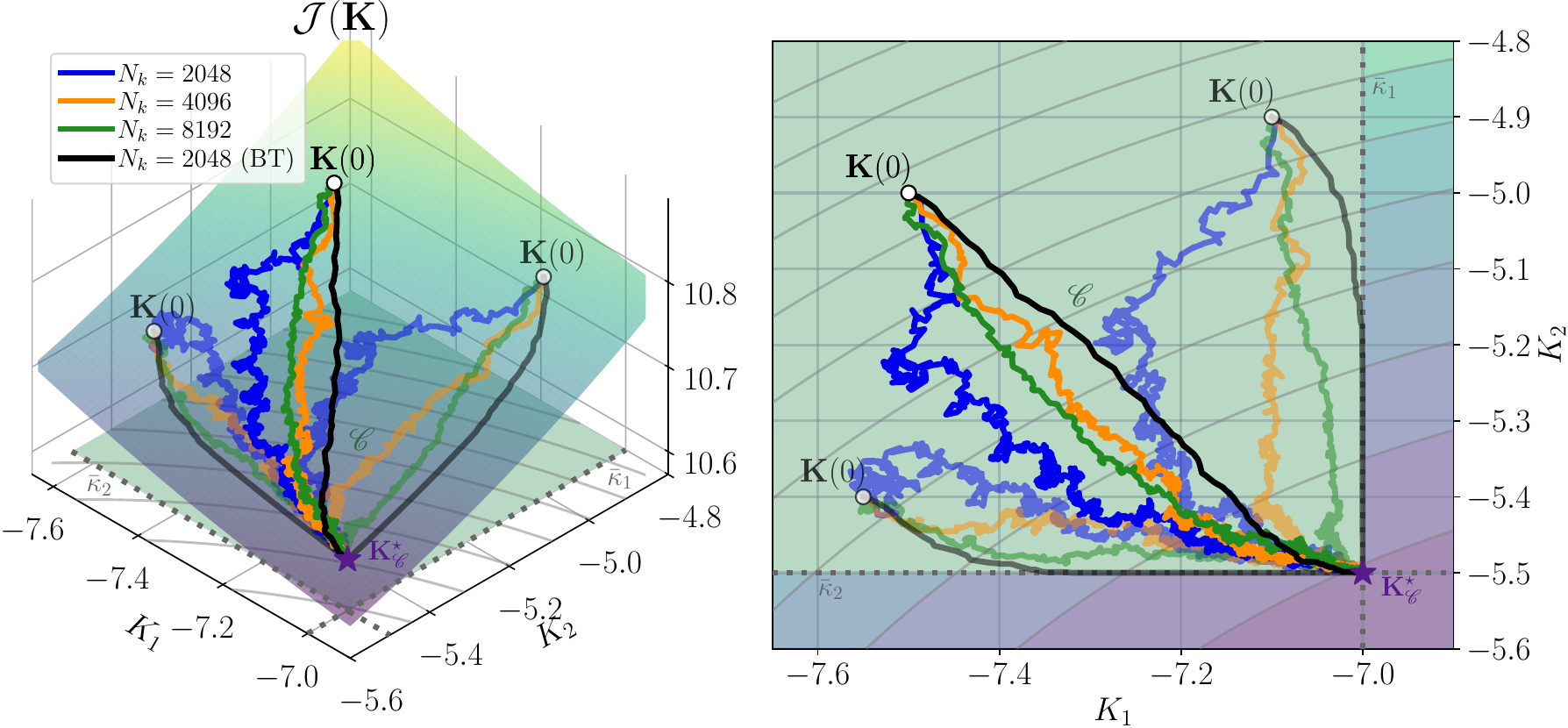}
    \caption{Cost of the mean controller (left) and mean gains (right) for Algorithm~\ref{alg_model_free} and its variant without BT.}
    \label{fig_surface_model_free}
\end{figure}
Figure~\ref{fig_surface_model_free} shows that the mean gains approach $\bK_{\sC}^\star$ with and without BT for the three initial gain pairs considered above.
Projection and one-sided exploration preserve feasibility in both methods.
With BT, Theorem~\ref{thm_model_free}(b) guarantees finite, nonincreasing cost along each run, whereas without BT the cost may increase.
\begin{figure}[htbp]
    \centering
    \includegraphics[width=\linewidth]{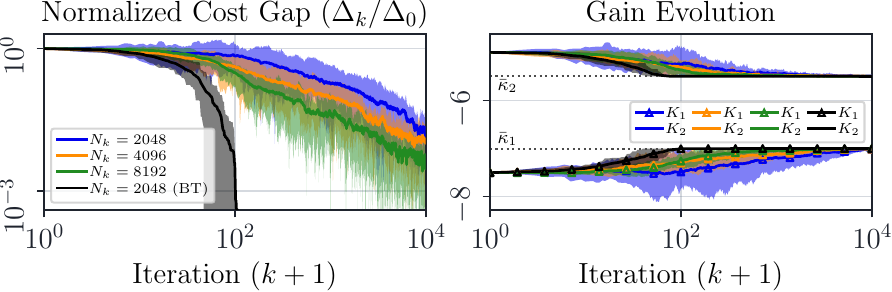}
    \caption{Mean of the normalized cost gaps (left) and mean gains (right). Bands show point-wise 10th--90th percentiles over 20 runs.}
    \label{fig_model_free}
\end{figure}
For $\bK^0=(-7.5,-5.0)$, Figure~\ref{fig_model_free} shows that the mean normalized cost gap decreases faster with BT, falling below $10^{-3}$ after approximately $100$ iterations.
Without BT, larger batch sizes yield smaller final mean cost gaps and reduce the variability of the gain trajectories.

\section{Conclusions and Future Work}
\label{section_conclusions}

We studied gradient-flow training of residual ReLU controllers for homogeneously constrained scalar LQR. 
First, we showed that the constrained gain problem has a unique finite-cost KKT point, whose piecewise-linear controller is optimal among all admissible controllers.
Second, we established that the projected weight flow induces an exact projected mirror flow on the residual gains with a hypentropy potential and one feasible half-line per dual coordinate.
Additionally, the projected weight flow is globally well-posed and preserves feasibility and activation groups.
Third, we proved that the cost gap decays exponentially, and that the gains and weights converge exponentially to the optimal gain pair and to an initialization-dependent global minimizer, respectively.
Fourth, for discounted costs, we proposed a model-free algorithm with exact policy evaluation from noiseless transitions.
Projected updates and one-sided exploration ensure feasibility, while the Bellman acceptance test preserves finite cost.
The weight iterates generated by the proposed algorithm converge almost surely to the same weight limit as the continuous flow from the same initialization.
Finally, numerical simulations illustrate the convergence properties of the proposed methods across different scenarios.
Together, these results reveal how initialization shapes the optimization geometry and selects a particular weight realization of the unique optimal gain pair.
Future work will examine whether the mirror-flow characterization extends to vector states, where activation boundaries can rotate during training, and to nonhomogeneous constraints.

\bibliographystyle{agsm}  
\bibliography{bib/ref}

\end{document}